\documentclass[11pt,reqno]{amsart}
\usepackage{amsmath,amssymb,amsthm,mathtools}
\usepackage[square,numbers,sort&compress]{natbib}
\usepackage[pagewise]{lineno}
\usepackage{tikz}
\usepackage{booktabs}
\usepackage{array}
\usepackage{enumitem}
\usepackage[colorlinks=true,linkcolor=blue,citecolor=blue,urlcolor=blue]{hyperref}

\newtheorem{theorem}{Theorem}[section]
\newtheorem{lemma}[theorem]{Lemma}

\newtheorem{corollary}[theorem]{Corollary}
\theoremstyle{definition}

\theoremstyle{definition}

\newtheorem{example}[theorem]{Example}

\theoremstyle{remark}
\newtheorem{remark}[theorem]{Remark}

\title[Projected Dynamics of Tree Shifts]
{Projected Dynamics of Tree Shifts: Mixing, Soficity and Entropy}

\author[Jung-Chao Ban]{Jung-Chao Ban\textsuperscript{1,2}}

\author[Guan-Yu Lai]{Guan-Yu Lai\textsuperscript{3}}

\author[Wu-Xuan Su]{Wu-Xuan Su\textsuperscript{1}}

\author[Yu-Liang Wu]{Yu-Liang Wu\textsuperscript{4}}



\begin{document}

\maketitle

\begin{center}
\small
\textsuperscript{1}Department of Mathematical Sciences,
National Chengchi University, Taipei 11605, Taiwan

\medskip

\textsuperscript{2}Mathematics Division,
National Center for Theoretical Sciences,
National Taiwan University, Taipei 10617, Taiwan

\medskip

\textsuperscript{3}Department of Natural Science,
Center for General Education,
Chang Gung University, Taoyuan 333323, Taiwan

\medskip

\textsuperscript{4}Department of Mathematics,
Technion, Haifa, Israel

\medskip

\textbf{Correspondence:}
Guan-Yu Lai (gylai@cgu.edu.tw)
\end{center}

\medskip

\begin{abstract}
Motivated by recent developments on projective subdynamics of multidimensional shifts of finite type, we introduce projected systems associated with tree shifts. These systems provide a natural one-dimensional framework for studying symbolic dynamics on trees and form a bridge between tree shifts and classical one-dimensional symbolic
dynamics. For projected systems of hom Markov tree shifts, we characterize transitivity and prove that, under transitivity, topological mixing, being
a shift of finite type, being the full shift, and a simple local condition on the defining transition matrix are equivalent. We introduce the surface entropy and the hidden entropy, establish an entropy decomposition, and
characterize the positivity of entropy. We also investigate the automata-theoretic complexity of projected systems: we establish a sufficient condition for soficity, construct a projected system that is
sofic but not of finite type, and exhibit a transitive projected system that is not sofic. Although soficity may fail, we prove that the language of every projected system of a hom Markov tree shift is decidable, and
hence every such system is effective. Finally, we prove that every ray projection of a tree shift of finite type is sofic.
\end{abstract}

\maketitle
\section{Introduction}

Classical symbolic dynamics studies dynamical systems generated by the shift action on sequences over a finite alphabet and has become one of the central subjects in dynamical systems. Over the past several decades, it has developed deep connections with ergodic theory, information theory, coding theory, automata theory, and theoretical computer science. We refer the reader to the monograph of Lind and Marcus \cite{LM-1995} for a comprehensive introduction to one-dimensional symbolic dynamics.

Tree shifts (defined in Section~\ref{sec2}), introduced by Aubrun and Béal \cite{AB-TCS2012}, provide a natural extension of symbolic dynamics from one-dimensional lattices to rooted trees, or equivalently, to free semigroups. Instead of indexing configurations by $\mathbb Z$ or $\mathbb N$, configurations are indexed by the vertices of an infinite rooted tree, giving rise to substantially richer combinatorial and dynamical structures. Besides their intrinsic interest in symbolic dynamics, tree shifts are closely related to finite tree automata, formal languages, cellular automata on trees, and symbolic systems over free groups and free semigroups.

Since their introduction, tree shifts have been extensively studied from several different perspectives. Aubrun and Béal \cite{AB-TCS2012} established the foundations of tree shifts and tree shifts of finite type using finite tree automata and investigated their basic structural properties. Subsequently, Ceccherini-Silberstein, Coornaert, Fiorenzi and \v{S}uni\'{c} \cite{CCFS2013} further developed the symbolic dynamical framework of tree shifts over free semigroups, revealing deep connections between symbolic dynamics and automata theory. From the viewpoint of dynamical systems, Petersen and Salama \cite{PS-2017complexity,petersen2020entropy} established fundamental results on the entropy of tree shifts, while Ban and his collaborators \cite{ban2017tree,ban2022topological,ban2017mixing,BAN_LAI_TSAI_2026} systematically investigated hom Markov tree shifts, obtaining complete characterizations of irreducibility, mixing properties, entropy positivity, Li--Yorke chaos, and related dynamical phenomena. These results reveal that hom Markov tree shifts possess considerably stronger rigidity than general tree shifts and provide an effective framework for studying symbolic dynamics on trees.

The development of symbolic dynamics may therefore be viewed as a progression from one-dimensional shifts to multidimensional shifts and, more recently, to symbolic systems on trees. While the theory of one-dimensional symbolic dynamics is now highly developed, symbolic dynamics on trees remains comparatively less understood. One of the main reasons is that the branching geometry of trees creates new combinatorial phenomena that have no counterparts in the classical one-dimensional setting.

Despite these significant developments, most existing works focus on the intrinsic dynamics of tree shifts themselves. Comparatively little attention has been paid to one-dimensional symbolic systems naturally induced from tree shifts. Given a tree shift, one may project an admissible tree onto a fixed level (Section \ref{sec2}) or a fixed ray (Section \ref{sec6}), thereby obtaining a one-dimensional symbolic system. Such projections preserve part of the symbolic information while considerably simplifying the underlying tree structure.

Unlike classical factor maps, however, tree projections collapse the branching structure of the original tree while retaining only partial symbolic information. Consequently, many fundamental symbolic and dynamical properties of the resulting one-dimensional systems become far from obvious.

Projecting a higher-dimensional symbolic system to a lower-dimensional one is one of the fundamental constructions in symbolic dynamics. Projection and factor constructions have long played a central role in the study of symbolic dynamical systems. They provide effective symbolic representations of more complicated dynamics and have been extensively used in the study of factor maps and hidden Markov systems \cite{BoylePetersen}. In multidimensional symbolic dynamics, related projection phenomena have also been investigated from several viewpoints, including recursive properties of multidimensional symbolic systems \cite{Hochman} and the classification of sofic projective subdynamics of multidimensional shifts of finite type \cite{PavlovSchraudner}. Motivated by these developments, we investigate projections arising naturally from tree shifts. The resulting projected systems (defined in Section~\ref{sec2}) provide a natural bridge between tree shifts and classical one-dimensional symbolic dynamics.

Projected systems are not merely auxiliary objects. They encode part of the tree dynamics in a genuine one-dimensional symbolic system while preserving enough combinatorial information to reflect the underlying tree structure. Consequently, they are of independent interest both as projections of tree shifts and as one-dimensional symbolic systems in their own right. At the same time, their dynamical behavior may differ substantially from that of both the original tree shift and classical one-dimensional Markov shifts. For instance, even when the original tree shift is a tree shift of finite type, its projected system need not be a shift of finite type and may even fail to be sofic. In fact, Theorem~\ref{Thm2.9} shows that non-soficity can occur even when the projected system is transitive. Moreover, it remains unclear to what extent projection preserves the dynamical and entropy properties of the original tree shift.

Another motivation comes from the theory of random substitutions, which has become an active research topic in symbolic dynamics; see, for example, \cite{Gohlke2023,RustSpindeler2018,Gohlke2020,PhilippGohlke2019,MitchellRutar2024}. Every hom Markov tree shift naturally gives rise to a constant-length random substitution. Indeed, each symbol $a\in A$ may be replaced by any admissible $d$-tuple of its children,
\[
a
\longmapsto
\{a_1\cdots a_d:
M_{a,a_i}=1,\ i=1,\ldots,d\}.
\]
Thus each symbol is associated with a finite collection of substitution words of the same length, which is precisely the defining mechanism of a constant-length random substitution. Consequently, projected systems admit a natural interpretation as one-dimensional symbolic systems generated by such substitutions. This viewpoint naturally leads to recognition problems in symbolic dynamics. Motivated by the recognition problem for random substitution subshifts introduced by Gohlke, Rust, and Spindeler \cite{PhilippGohlke2019}, we investigate the corresponding recognition problem for projected systems of hom Markov tree shifts. In particular, under transitivity, we characterize when the projected system is a shift of finite type, establish a sufficient criterion for soficity, and construct an explicit projected system that is sofic but not of finite type. We further exhibit a transitive projected system that is not sofic, showing that finite-state representability can fail even in the presence of strong recurrence. Motivated by Hochman's theory of effective
symbolic dynamics~\cite{Hochman}, we nevertheless prove that the language of every projected system arising from a hom Markov tree shift is decidable, and hence every such projected system is effective.

These observations naturally lead to the following fundamental questions, which form the starting point of the present work.

\begin{enumerate}
\item
When is a projected system transitive or topologically mixing?

\item
What symbolic and computability properties do projected systems possess?

\item
How does projection reflect the entropy of the original tree shift?

\item
To what extent can the dynamics of a tree shift be recovered from its projected systems?
\end{enumerate}

The main purpose of this paper is to answer the questions above by
developing a systematic theory of projected systems. Our approach combines techniques from symbolic dynamics, automata theory, computability theory, and entropy theory. Rather than treating projected systems merely as auxiliary
objects, we investigate them as one-dimensional symbolic systems in
their own right and establish a unified theory describing their
dynamical, symbolic, and entropic properties.

\subsection{Main Contributions}

The main contributions of this paper are summarized as follows.

First, we develop a dynamical theory for projected systems of hom Markov tree shifts. Theorem~\ref{Thm3.1} characterizes transitivity in terms of both connecting lengths and the defining transition matrix. Building on this characterization, Theorem~\ref{thm:mixing-dichotomy} shows that, under transitivity, topological mixing, being a shift of finite type, being the full shift, and a simple one-step combinatorial condition on the defining transition matrix are all equivalent. These results reveal that the dynamics of transitive projected systems are completely determined by a simple local combinatorial condition.

Second, we investigate the symbolic and computability structure of projected systems. Theorem~\ref{thm:finite-alignment} establishes a sufficient criterion for
soficity based on finite alignment, while Theorem~\ref{ex:sofic-not-sft} constructs an
explicit projected system that is sofic but not a shift of finite type. In sharp contrast, Theorem~\ref{Thm2.9} gives a transitive projected system that is not sofic. Thus, even transitivity does not guarantee that the
projected language admits a finite labeled-graph presentation. Nevertheless, Theorem~\ref{thm:effective} proves that the language of every projected system arising from a hom Markov tree shift is decidable, and hence that every such system is effective. Together, these results distinguish the finite-type, sofic, and effective levels of symbolic complexity within the class of projected systems.

Third, we introduce two new entropy invariants, called the surface entropy
and the hidden entropy, which measure two complementary aspects of the
complexity of tree shifts. Theorems~\ref{thm:surface-entropy}
and~\ref{thm h_H} establish their existence.
Theorem~\ref{thm:entropy-decomposition} proves the entropy decomposition
\[
\max\{h_S,h_H\}
\le
h_T
\le
h_S+h_H,
\]
which separates the tree entropy into the visible complexity captured by the
projected system and the hidden branching complexity. Under a natural
assumption, the surface entropy is a constant multiple of the entropy of the
projected system, see \eqref{h_Sandfpi} in Theorems~\ref{thm:surface-entropy}, yielding explicit upper and lower bounds for the tree
entropy in terms of the projected entropy and the hidden entropy.
Consequently, the projected system provides an effective one-dimensional
tool for studying the entropy of the original tree shift. Finally,
Theorem~\ref{thm:positive-characterization} characterizes the positivity of entropy for hom
Markov tree shifts.

Finally, we investigate ray projections of tree shifts of finite type. Theorem~\ref{thm ray1} proves that every ray projection is a one-dimensional sofic shift, while Theorems~\ref{thm ray2} and~\ref{thm ray3} characterize its mixing property and entropy whenever it is irreducible. These results show that ray projections admit a substantially more rigid structure than level projections and can be completely described within the classical theory of one-dimensional sofic shifts.
\subsection{Organization}
The remainder of this paper is organized as follows. Section~\ref{sec2} develops the theory of level projected systems. After introducing the necessary preliminaries, we study transitivity, topological mixing, and finite-type
rigidity, followed by soficity, non-soficity, decidability, and entropy decomposition. Section~\ref{sec6} develops the corresponding theory for ray projections, including their soficity, mixing properties, and entropy. Section~\ref{secproof} contains the proofs of all results stated in the preceding sections.

\section{Level projections}\label{sec2}

\subsection{Preliminaries}
In this section, we recall the basic notions from one-dimensional symbolic dynamics and tree shifts that will be used throughout the paper. We then introduce projected systems, which serve as the primary objects of study in the subsequent sections. 

We begin with a brief review of one-dimensional symbolic dynamics. Let $A$ be a finite alphabet and let $\mathbb{N}$ denote the set of positive integers. We endow $A^{\mathbb N}$ with the product topology, where $A$ is equipped with the discrete topology. Let $\sigma:A^{\mathbb N}\to A^{\mathbb N}$ be the shift map defined by $(\sigma x)_n=x_{n+1}, \forall n\in\mathbb N$. A subset $X\subseteq A^{\mathbb N}$ is called
$\sigma$-invariant if $\sigma(X)\subseteq X$. A \emph{subshift} is a closed and $\sigma$-invariant subset of $A^{\mathbb N}$. For $x\in A^{\mathbb N}$, let $L(x)$ denote the set of all finite words occurring in $x$. The \emph{language} of a subset $X\subseteq A^\mathbb N$ is $L(X)=\cup_{x\in X}L(x)$. A subshift $X$ is called \emph{transitive} if for every $u,v\in L(X)$ there exists a word $w$ such that $uwv\in L(X)$. It is called \emph{topologically mixing} if for every $u,v\in L(X)$ there exists $N\in\mathbb N$ such that for every
$n\ge N$ there exists a word $w$ of length $n$ satisfying $uwv\in L(X)$. A subshift is called a \emph{shift of finite type} (SFT) if it is defined by a finite set of forbidden words. Every shift of finite type can be represented by a finite graph. A subshift is called \emph{sofic} if its language is accepted by a finite labelled graph.

We next recall the notion of tree shifts, which generalize
one-dimensional symbolic dynamics from sequences to rooted trees. Let $\Sigma$ be a finite set with $|\Sigma|=d\ge 2$. For $n\ge 0$, let $\Sigma^n$ denote the set of all words of length $n$ over $\Sigma$, where $\Sigma^0=\{\epsilon\}$ and $\epsilon$ denotes the empty word. Then $\Sigma^*=\bigcup_{n=0}^{\infty}\Sigma^n$ is the free monoid generated by $\Sigma$. We regard $\Sigma^*$ as the rooted $d$-ary tree, where each vertex $v\in\Sigma^*$ has children
$vi$, $i\in\Sigma$. For $u,v\in\Sigma^*$, we write $uv$ for the concatenation of $u$ and $v$, and for $v\in\Sigma^n$ we write $|v|=n$ for the length of $v$. A \emph{tree configuration} is a map $t:\Sigma^*\to A$. The set of all tree configurations, denoted by $A^{\Sigma^*}$, is called the \emph{full tree shift} over $A$ and is endowed with the product topology. For each $i\in\Sigma$, define the shift map
$\sigma_i:A^{\Sigma^*}\to A^{\Sigma^*}$ by $(\sigma_i t)(v)=t(iv), \forall v\in\Sigma^*$. A subset $T\subseteq A^{\Sigma^*}$ is called a \emph{tree shift} if it
is closed and invariant under $\sigma_i$ for every $i\in\Sigma$. Let $R_i\subseteq A\times A, \forall i\in\Sigma$ be binary relations on A. The \emph{Markov tree shift} determined by $\mathcal R=\{R_i:i\in\Sigma\}$ is
\[
T_{\mathcal R}
=
\Bigl\{
t\in A^{\Sigma^*}:
(t(x),t(xi))\in R_i
\text{ for all }x\in\Sigma^*,\ i\in\Sigma
\Bigr\}.
\]
Each relation $R_i$ can be represented by a $|A|\times |A|$ 0-1 matrix $M_i$ defined by
\[
(M_i)_{ab}=1
\quad\Longleftrightarrow\quad
(a,b)\in R_i,
\qquad a,b\in A.
\]
If $R_i=R$ for all $i\in\Sigma$, or equivalently, $M_i=M$ for all $i\in\Sigma$, then \(T_{\mathcal R}\) is called a \emph{hom Markov tree shift}. In this case we simply write \(T_M\). For a configuration $t\in A^{\Sigma^*}$ and a subset $K\subseteq\Sigma^*$, let $t|_K$ denote the \emph{restriction} of $t$ to $K$. Define $T_K=\left\{t|_K:  t\in T \right\}$. The set $T_K$ is called the \emph{projection of $T$ onto $K$}. For $u,v\in\Sigma^*$, define $
d_\Sigma(u,v)=|[u]\setminus[v]|+|[v]\setminus[u]|$. For finite subsets $K_1,K_2\subseteq\Sigma^*$, define $
d(K_1,K_2)=
\min_{u\in K_1,\;v\in K_2}
d_\Sigma(u,v)$. For $w\in\Sigma^*$ and $K\subseteq\Sigma^*$, write $
wK=\{wv:v\in K\}$. For $v\in\Sigma^*$, define $[v]=
\{u\in\Sigma^*:\exists\,w\in\Sigma^*
\text{ such that }uw=v\}$. A nonempty subset $K\subseteq\Sigma^*$ is called a \emph{subtree} if $[v]\subseteq K$ whenever $v\in K$. A tree shift $T$ is called \emph{transitive} if for any finite subtrees $K_1,K_2\subseteq\Sigma^*$, any
$h_1\in T_{K_1}$ and $h_2\in T_{K_2}$,
there exist $w\in\Sigma^*$ and $t\in T$ such that $t|_{K_1}=h_1$ and $t|_{wK_2}=h_2$. A tree shift $T$ is called \emph{topologically mixing} if for any finite subtrees $K_1,K_2\subseteq\Sigma^*$, there exists
$N\in\mathbb N$ such that for any
$h_1\in T_{K_1}$, $h_2\in T_{K_2}$, and any
$w\in\Sigma^*$ satisfying $
d(K_1,wK_2)\ge N$, there exists $t\in T$ such that $t|_{K_1}=h_1$ and $t|_{wK_2}=h_2$. A tree shift $T$ is called a \emph{tree shift of finite type} (TSFT) if there exist finitely many finite subsets $K_1,\ldots,K_m\subseteq \Sigma^*$ and finitely many forbidden configurations $h_j\in A^{K_j}$ such that $T$ consists precisely of those configurations whose restrictions do not contain any of the $h_j$. Every Markov tree shift is a TSFT.

Our main objects of study are the one-dimensional symbolic systems obtained by projecting a tree shift onto individual levels of the tree, namely the sets $\Sigma^n$ of words of length $n$. We now introduce this construction. Let $T$ be a tree shift. Define the \emph{projected system} $\pi (T)$ of $T$ by 
\[
\left\{x\in A^\mathbb{N} :\text{every finite subword of }x
\text{ appears in some level of a tree in }T \right\} .
\]
Equivalently,
\[
\pi (T)=\left\{x\in A^\mathbb{N} :
\forall 1\leq n\leq m, \exists t\in T \text{ and }\ell\geq 0\ni (x_i)_{i=n}^m\in L(t|_{\Sigma^\ell})\right\}.
\]
It is easy to verify that $\pi(T)$ is a closed and
$\sigma$-invariant subset of $A^{\mathbb N}$, and hence a subshift. In the following sections, we investigate its mixing properties, soficity, and entropy.

\subsection{Transitivity, Mixing, and Finite-Type Rigidity}\label{sec3}
In this section, we investigate the dynamics of projected systems associated with hom Markov tree shifts. We first characterize transitivity by relating it to both connecting lengths and the defining matrix. We then establish a rigidity theorem showing that, under transitivity, topologically mixing, being a shift of finite type, being the full shift, and a simple one-step condition on the defining matrix are all equivalent.

The following notion will be used to characterize transitivity. Let $X$ be a subshift over a finite alphabet $ A$. For $u,v\in L(X)$, denote the set of connecting lengths between $u$ and $v$ by
\[
N(u,v)
=
\{n\geq 0 :
\exists w\in A^n
\text{ such that }
uwv\in L(X)\}.
\]
Throughout this section, let $T_M\subseteq A^{\Sigma^*}$ be a hom Markov tree-shift with $\Sigma=\{0,1, ...,d-1\}$ and $M$ has no zero rows and no zero columns, and let $\pi(T_M)$ denote its projected system.

Our first result characterizes transitivity of projected systems in terms of both connecting lengths and the defining matrix.

\begin{theorem}\label{Thm3.1}
The following are equivalent.
\begin{enumerate}
\item $\pi(T_M)$ is transitive.

\item For every $u,v\in L(\pi(T_M))$, the set $N(u,v)$ has bounded gaps.

\item For every $a,b\in A$, there exist
$c\in A$ and $k\ge0$ such that
\[
(M^k)_{c,a}>0
\qquad\text{and}\qquad
(M^k)_{c,b}>0.
\]
\end{enumerate}
\end{theorem}

The previous theorem characterizes when the projected system is transitive. The next theorem shows that, once transitivity is assumed, its dynamical behavior becomes remarkably rigid: topologically mixing, being a shift of finite type, being the full shift, and a simple local
condition on the defining matrix are all equivalent.

\begin{theorem}\label{thm:mixing-dichotomy}
 Assume that $\pi(T_M)$ is transitive. Then the following are equivalent.

\begin{enumerate}
\item $\pi(T_M)$ is topologically mixing.
\item $\pi(T_M)$ is a shift of finite type.
\item $\pi(T_M)=A^{\mathbb N}$.
\item For every $d$-tuple $(c_1,\ldots,c_d)\in A^d$, there exists
$c\in A$ such that
\[
M_{c,c_i}=1,\qquad i=1,\ldots,d.
\]
\end{enumerate}
\end{theorem}

Theorem~\ref{thm:mixing-dichotomy} shows that, under transitivity, the projected system exhibits a remarkable rigidity phenomenon: topologically mixing, being a shift of finite type, and being the full shift are all equivalent. Consequently, the mixing behavior of the projected system is
completely determined by a simple local condition on the defining matrix. Although the theorem completely characterizes mixing for $\pi(T_M)$, it does not imply any direct relationship between the mixing behavior of $\pi(T_M)$ and that of the underlying tree shift $T_M$. The following example demonstrates that these two notions of mixing are independent.

\begin{example}
The following example illustrates that the tree mixing property of $T_M$ and the topologically mixing property of its projected system $\pi(T_M)$ are independent, even when $|\Sigma|=2$.
\begin{center}
\begin{tabular}{c|c|c}
$M$ & $T_M$ & $\pi(T_M)$\\
\hline
11,10
& tree mixing
& topologically mixing\\[2mm]

11,01
& not tree mixing
& topologically mixing\\[2mm]

001,100,011
& tree mixing
& not topologically mixing\\[2mm]

01,10
& not tree mixing
& not topologically mixing
\end{tabular}
\end{center}
For the first two matrices, condition (4) of
Theorem~\ref{thm:mixing-dichotomy} is satisfied. Hence $\pi(T_M)$ is topologically mixing. For the last two matrices, condition (4) fails. By Theorem~\ref{thm:mixing-dichotomy}, $\pi(T_M)$ is not topologically mixing. Consequently, all four possible combinations of tree mixing and projected mixing occur. Therefore, neither the mixing property of the tree shift $T_M$ nor that of its projected system $\pi(T_M)$ determines the other.
\end{example}

\begin{remark}
The main difficulty is that topologically mixing is a global property, whereas Theorem \ref{thm:mixing-dichotomy} {\rm(4)} is purely local. The key idea is to exploit the homogeneous structure of the tree shift. Once Theorem \ref{thm:mixing-dichotomy} {\rm(4)} fails, the occurrences of suitable words become restricted to a fixed residue class modulo $d$, producing infinitely many forbidden connecting lengths. Conversely, Theorem \ref{thm:mixing-dichotomy} {\rm(4)} provides enough local flexibility to construct arbitrary level words.
\end{remark}

\subsection{Soficity, Non-Soficity, and Computability}\label{sec4}
In the previous section, we proved that a transitive projected system is a shift of finite type if and only if it is the full shift. This rigidity raises two distinct questions. First, can a projected system be sofic
without being of finite type? Second, must every projected system admit a finite labeled-graph presentation? We first establish a sufficient condition for soficity based on a finite alignment property. Although motivated by projected systems of hom Markov
tree shifts, the criterion applies to arbitrary one-sided subshifts. We then use it to construct an explicit projected system that is sofic but not of finite type. In contrast, we subsequently construct a transitive projected system that is not sofic. Finally, we show that, despite this failure of finite-state representability, every projected language arising
from a hom Markov tree shift is decidable.

The following theorem provides the desired sufficient condition.
\begin{theorem}\label{thm:finite-alignment}
Let $X\subseteq A^{\mathbb N}$ be a subshift. Suppose there exist finite sets $D_1,\ldots,D_s\subseteq A^*$ such that, for every finite word $u\in A^*$, $u\in L(X)$ if and only if $u$ is a subword of a word in $L_0:=\cup_{i=1}^sD_i^*$. Then $X$ is sofic.
\end{theorem}

Combining Theorem~\ref{thm:finite-alignment} with the classical characterization of shifts of finite type by minimal forbidden words immediately yields the following consequence.

\begin{corollary}\label{cor:finite-alignment}
Let $X$ satisfy the assumptions of
Theorem~\ref{thm:finite-alignment}. If the minimal forbidden words of $X$ have unbounded lengths, then $X$ is sofic but not an SFT.
\end{corollary}

We now apply the finite alignment criterion to construct a projected system that is sofic but not a shift of finite type. The following theorem shows that the rigidity phenomenon established in Section~\ref{sec3} does not extend to soficity.

\begin{theorem}\label{ex:sofic-not-sft}
There exists a hom Markov tree shift whose projected system is sofic but not a shift of finite type.
\end{theorem}

\begin{remark}
The proof separates two distinct issues. The first is to identify a finite collection of admissible building blocks that generates the entire language of the projected system. This finite-alignment description yields a finite labeled-graph presentation and hence proves soficity. The second is to construct minimal forbidden words of arbitrarily large lengths, which
excludes the finite-type property. Thus the example separates soficity from finite type within the class of projected systems. However, such a finite alignment need not exist in general: as the next theorem shows, a projected system may fail to be sofic even when it is transitive.
\end{remark}

The preceding results naturally raise the question of whether every projected system of a hom Markov tree shift must be sofic. The following theorem gives a negative answer, even under transitivity.

\begin{theorem}\label{Thm2.9}
There exists a hom Markov tree shift whose projected system is transitive
but not sofic.
\end{theorem}

Theorem~\ref{Thm2.9} shows that projection may
destroy finite-state representability even when transitivity is preserved. Nevertheless, non-soficity does not preclude an effective symbolic description. Recall that a subshift is called \emph{effective} if it is
defined by a recursively enumerable set of forbidden words, and that a language is called \emph{decidable} if there exists an algorithm that determines, in finite time, whether an arbitrary finite word belongs to it.
Motivated by Hochman's theory of effective subdynamics for multidimensional symbolic systems~\cite{Hochman}, we prove the following result.

\begin{theorem}\label{thm:effective}
Let $T_M$ be a hom Markov tree shift. Then the language
$L(\pi(T_M))$ is decidable. Consequently, $\pi(T_M)$ is an effective
subshift.
\end{theorem}

\subsection{Surface entropy, hidden entropy, and entropy decomposition}\label{sec5}

The previous two subsections investigated projected systems from the viewpoints of dynamics and symbolic structure. We now study their quantitative complexity through entropy. After recalling the classical entropy of one-dimensional subshifts and the tree entropy of tree shifts, we introduce two new entropy invariants, called the surface entropy and the hidden entropy. These two quantities measure different
aspects of complexity visible from level projections and hidden inside the tree structure, respectively. We then establish an entropy decomposition and derive equivalent characterizations of positive entropy for hom Markov tree shifts.

We begin with the classical entropy of one-dimensional subshifts. Let $X\subseteq A^{\mathbb N}$ be a subshift. For $n\ge1$, let $L_n(X):=L(X)\cap A^n$ denote the set of words of length $n$ appearing in $X$. The \emph{topological entropy} $h(X)$ of $X$ is defined by
\begin{equation}\label{h}
    h(X)
=
\lim_{n\to\infty}
\frac{1}{n}\log |L_n(X)|.
\end{equation}
Throughout this paper, the notation $|\cdot|$ denotes both the cardinality of a set and the length of a word. The intended meaning will always be clear from the context. We remark that the limit in \eqref{h} exists; see \cite{LM-1995}. Indeed, for any $m,n\ge1$,
\[
|L_{m+n}(X)|\le |L_m(X)|\,|L_n(X)|,
\]
so the sequence $a_n=\log |L_n(X)|$ is subadditive. It therefore follows from Fekete's lemma \cite{Fekete1923} that
\[
\lim_{n\to\infty}\frac{a_n}{n}
=
\inf_{n\ge1}\frac{a_n}{n}.
\]

We next recall the notion of tree entropy, which measures the
exponential growth rate of admissible finite tree patterns. For a tree-shift $T\subseteq A^{\Sigma^*}$ and a finite set
$K\subseteq\Sigma^*$, we write $T_K=\{t|_K:t\in T\}$. The \emph{tree entropy} $h_T(T)$ of $T$ is defined by 
\[
h_T(T)
=
\lim_{n\to\infty}
\frac{1}{|\Delta_n|}
\log |T_{\Delta_n}|=\inf_{n\geq 0} \frac{1}{|\Delta_n|}
\log |T_{\Delta_n}|.
\]
The existence of the limit is obtained by Petersen and Salama \cite{PS-2017complexity, petersen2020entropy}. 

Unlike the tree entropy, which counts entire tree patterns, the surface entropy records only the complexity visible on individual levels. The \emph{surface entropy} $h_S(T)$ of $T$ is defined by
\begin{equation}\label{h_S}
h_S(T)
=
\lim_{n\to\infty}
\frac{1}{|\Delta_n|}
\log |T_{\Sigma^n}|.
\end{equation}
In the following theorem, we prove that the surface entropy is well-defined and establish its relationship with the entropy of the projected system.
\begin{theorem}\label{thm:surface-entropy}
Let $T$ be a tree-shift. Then the limit defining the surface entropy \eqref{h_S} exists. Moreover,
\[
h_S(T)=\inf_{n\ge0}\frac{(|\Sigma|-1)\log|T_{\Sigma^n}|}{|\Sigma|^{n+1}}.
\] 
Furthermore, if every word in $T_{\Sigma^n}$ appears as a subword of some point in $\pi(T)$ for every $n\ge0$, then
\begin{equation}\label{h_Sandfpi}
h_S(T)
=
\frac{|\Sigma|-1}{|\Sigma|}
\,h(\pi(T)).
\end{equation}
\end{theorem}

The surface entropy records the information visible on individual levels. To measure the remaining complexity inside the tree, we introduce the hidden entropy. For each $n\ge0$ and $u\in T_{\Sigma^n}$, let
\[
T_{\Delta_n}(u)
=
\{v\in T_{\Delta_n}:v|_{\Sigma^n}=u\}.
\]
 The \emph{hidden entropy} of $T$ is defined by
\begin{equation}\label{h_H}
h_H(T)
=
\lim_{n\to\infty}
\frac{1}{|\Delta_n|}
\log
\max_{u\in T_{\Sigma^n}}
|T_{\Delta_n}(u)|.
\end{equation}
It measures the maximal exponential growth rate of the number of admissible extensions of a fixed level word. As for the surface entropy, we first verify that the above definition is well defined.

\begin{theorem}\label{thm h_H}
    Let $T$ be a tree-shift. Then the limit defining the hidden entropy \eqref{h_H} exists. Moreover,
    \begin{equation}\label{Heq0}
         h_H(T)=\inf_{n\geq 0}\frac{|\Sigma|-1}{|\Sigma|^{n+1}}
\log\max_{u\in T_{\Sigma^n}}|T_{\Delta_n}(u)|+o(1).
    \end{equation}
\end{theorem}

\subsubsection{Entropy decomposition}
The tree entropy reflects both the number of possible level words and the number of admissible extensions compatible with a fixed level word. These two quantities are measured respectively by the surface entropy and the hidden entropy. We next relate these three notions by deriving upper and lower bounds for the tree entropy.

\begin{theorem}\label{thm:entropy-decomposition}
Let $T$ be a tree-shift. Then
\[
\max\{h_S(T),h_H(T)\}
\le
h_T(T)
\le
h_S(T)+h_H(T).
\]
\end{theorem}

Theorem~\ref{thm:entropy-decomposition} separates the complexity of a tree
shift into two complementary components: the complexity visible on
individual levels and the hidden branching complexity inside the tree.
Moreover, under the assumption of
Theorem~\ref{thm:surface-entropy}, the surface entropy satisfies
\[
h_S(T)=\frac{|\Sigma|-1}{|\Sigma|}h(\pi(T)),
\]
so the entropy decomposition may be rewritten as
\[
\max\left\{
\frac{|\Sigma|-1}{|\Sigma|}h(\pi(T)),
\,h_H(T)
\right\}
\le
h_T(T)
\le
\frac{|\Sigma|-1}{|\Sigma|}h(\pi(T))
+h_H(T).
\]
Thus, the entropy of the projected system provides quantitative
information about the entropy of the original tree shift, while the hidden
entropy measures the remaining branching complexity that is invisible from
the projected system. The following example shows that these two contributions are genuinely different by demonstrating that both inequalities can be strict.

\begin{example}\label{ex:strict-entropy}
Let $A=\{0, 1, 2\}$, $|\Sigma|=2$ and $M$ is 011,110,110. Equivalently,
\[
0\to1,2,\qquad
1\to0,1,\qquad
2\to0,1.
\]
We compute the tree entropy, the surface entropy, and the hidden entropy. For the tree entropy, let $W_n(i)$ denote the number of admissible patterns on $\Delta_n$ whose root is labeled by $i$. Then
\[
W_{n+1}(0)
=
(W_n(1)+W_n(2))^2,
\quad
W_{n+1}(1)
=
W_{n+1}(2)
=
(W_n(0)+W_n(1))^2,
\]
with the initial condition
$W_0(0)=W_0(1)=W_0(2)=1$. It follows by induction that
$W_n(0)=W_n(1)=W_n(2)=4^{2^n-1}$ for every $n\ge0$. Therefore
$|T_{\Delta_n}|=3\cdot4^{2^n-1}$, and hence $h_T(T_M)=\log2$.

We next compute the surface entropy. Observe that if the root of a $\Delta_2$ pattern is labeled by $1$, then each vertex on $\Sigma^1$ may be labeled by either $0$ or $1$. For a fixed vertex on $\Sigma^1$ with label $0$ or $1$, its two children may be chosen as any pair in $A^2$ except $(0,2)$ and $(2,0)$. Hence each such pair of children has exactly seven possible choices. Now label every vertex on level $n-2$ by $1$. Then each vertex on level $n-1$ may be labeled by either $0$ or $1$, and for each such vertex, the pair of its children on level $n$ has seven possible choices. These choices can be made separately for the $|\Sigma^{n-1}|$ vertices on
level $n-1$. Therefore $|T_{\Sigma^n}|=7^{|\Sigma^{n-1}|}=7^{2^{\,n-1}}$. Thus $h_S(T_M)=\frac{\log 7}{4}$.

Finally, we compute the hidden entropy. For every $v\in T_{\Sigma^n}$, every pattern in $T_{\Delta_n}(v)$ is determined by its restriction to $\Delta_{n-1}$. Hence $|T_{\Delta_n}(v)|\le |T_{\Delta_{n-1}}|$. Conversely, let \(u=1^{\Sigma^n}\). For every
\(w\in T_{\Delta_{n-1}}\), choose \(t_w\in T_M\) such that
\(t_w|_{\Delta_{n-1}}=w\). Define a pattern \(v\) on \(\Delta_n\) by \(v|_{\Delta_{n-1}}=w\) and \(v|_{\Sigma^n}=u\). Since \(M_{i1}=1\) for
every \(i\in A\), all edges from level \(n-1\) to level \(n\) are
admissible. Since every row of \(M\) is nonzero, this pattern extends to
some \(t\in T_M\). Hence \(v\in T_{\Delta_n}(u)\). Thus every \(w\in T_{\Delta_{n-1}}\) gives an element of
\(T_{\Delta_n}(u)\), while restriction to \(\Delta_{n-1}\) is injective. Therefore $|T_{\Delta_n}(u)|=|T_{\Delta_{n-1}}|$. Note that $|T_{\Delta_{n-1}}|=3\cdot 2^{|\Delta_{n-1}\setminus \{\epsilon\}|}=3\cdot 2^{2^n-2}$. It follows that $\max_{v\in T_{\Sigma^n}}
|T_{\Delta_n}(v)|
=|T_{\Delta_n}(u)|=
|T_{\Delta_{n-1}}|
=
3\cdot 2^{2^{n}-2}$, and hence $h_H(T_M)=\frac{\log2}{2}$.
\end{example}

Although Theorem~\ref{thm:entropy-decomposition} always provides upper and lower bounds for the tree entropy, it is natural to ask when these bounds are optimal. The next two corollaries characterize precisely the cases in which the upper and lower bounds become asymptotically sharp.

\begin{corollary}\label{cor:upper-equality}
We have the following assertions.
\begin{enumerate}
    \item The upper bound in Theorem~\ref{thm:entropy-decomposition} is attained if and only if
\begin{equation}\label{cor5.4 0}
    \frac{|T_{\Delta_n}|}{|T_{\Sigma^n}|}
=\max_{u\in T_{\Sigma^n}}
|T_{\Delta_n}(u)|
e^{o(|\Delta_n|)}.
\end{equation}
    \item The lower bound in Theorem~\ref{thm:entropy-decomposition} is attained if and only if
\begin{equation}\label{cor5.5 0}
\frac{|T_{\Delta_n}|}{|T_{\Sigma^n}|}
=
\max\!\left\{
1,
\,
\frac{\max_{u\in T_{\Sigma^n}}
|T_{\Delta_n}(u)|}{|T_{\Sigma^n}|}
\right\}
e^{o(|\Delta_n|)}.
\end{equation}
\end{enumerate}
\end{corollary}

The equality criteria in Corollary~\ref{cor:upper-equality} are generally difficult to verify directly. The following examples illustrate two situations in which they can be applied.

\begin{example}
Assume that, for every $n\ge0$, all nonempty sets
$T_{\Delta_n}(u)$, $u\in T_{\Sigma^n}$, have the same cardinality.
Then
\[
|T_{\Delta_n}|
=
\sum_{u\in T_{\Sigma^n}}
|T_{\Delta_n}(u)|
=
|T_{\Sigma^n}|
\max_{u\in T_{\Sigma^n}}
|T_{\Delta_n}(u)|.
\]
Hence the condition in Corollary~\ref{cor:upper-equality} (1)
is satisfied, and therefore
\[
h_T(T)=h_S(T)+h_H(T).
\]

In particular, suppose further that, for every $n\ge0$, every nonempty
set $T_{\Delta_n}(u)$, $u\in T_{\Sigma^n}$, has cardinality one. Equivalently, $|T_{\Delta_n}(u)|=1$ for every nonempty $T_{\Delta_n}(u)$. It follows that
\[
|T_{\Delta_n}|
=
\sum_{u\in T_{\Sigma^n}}
|T_{\Delta_n}(u)|
=
|T_{\Sigma^n}|.
\]
Since $\max_{u\in T_{\Sigma^n}}
|T_{\Delta_n}(u)|=1$, and $|T_{\Delta_n}|=|T_{\Sigma^n}|$, we obtain
\[
|T_{\Delta_n}|
=
\max\!\left\{
|T_{\Sigma^n}|,
\,
\max_{u\in T_{\Sigma^n}}
|T_{\Delta_n}(u)|
\right\}.
\]
Hence the condition in
Corollary~\ref{cor:upper-equality} (2) is satisfied. Since \[\max_{u\in T_{\Sigma^n}}|T_{\Delta_n}(u)|=1,\] it follows that $h_H(T)=0$. Together with
Corollary~\ref{cor:upper-equality} (1), we obtain
\[
h_T(T)
=
h_S(T)+h_H(T)
=
h_S(T).
\]
Therefore both equality criteria are satisfied.
\end{example}

The entropy decomposition not only compares the three entropy
quantities but also provides a powerful tool for studying their positivity. We now show that the positivity of the tree entropy can be reduced to the positivity of the surface entropy or the hidden entropy, which serves as the starting point for the complete characterization obtained below.

\subsubsection{Characterizations of positive entropy}

In this subsection, we investigate the positivity of the three entropies introduced in the previous subsection. As an immediate consequence of Theorem~\ref{thm:entropy-decomposition}, the positivity of the tree entropy is completely determined by the positivity of either the surface
entropy or the hidden entropy.

\begin{corollary}\label{cor:positive}
Let $T$ be a tree-shift. The tree entropy $h_T(T)$ is positive if and only if at least one of the surface entropy $h_S(T)$ and the hidden entropy $h_H(T)$ is positive.
\end{corollary}

Corollary~\ref{cor:positive} holds for arbitrary tree shifts. For projected systems, the surface entropy admits a more explicit interpretation. Under the additional assumption that every word in $T_{\Sigma^n}$ appears as a subword of some point in $\pi(T)$, the surface entropy is simply a constant multiple of the entropy of the projected system.

For hom Markov tree shifts, the entropy decomposition leads to a much stronger conclusion. The following theorem shows that all entropy quantities considered in this paper are simultaneously positive if and only if the defining matrix satisfies a simple combinatorial condition.

\begin{theorem}\label{thm:positive-characterization}
Let $T_M$ be a hom Markov tree-shift. Then the following conditions are equivalent.
\begin{enumerate}
\item $h_T(T_M)>0$.
\item $h_H(T_M)>0$.
\item $h_S(T_M)>0$.
\item The projected system $\pi(T_M)$ has positive entropy.
\item There exists a symbol $i\in A$ satisfying $\sum_{j\in A}M_{i,j}\ge2$.
\end{enumerate}
\end{theorem}
Theorem~\ref{thm:positive-characterization} establishes that the positivity of all entropy quantities considered in this paper is equivalent to a simple combinatorial property of the defining matrix. In particular, the positivity of the entropy of the projected system is equivalent to the positivity of the tree entropy, thereby connecting
one-dimensional symbolic dynamics with the dynamics of tree shifts. 

\begin{remark}
The main difficulty is that tree entropy intertwines two different sources of complexity: the visible complexity of level words and the hidden branching complexity inside the tree. The key idea is to separate these two contributions through the surface entropy and the hidden entropy. The entropy decomposition then provides a bridge between these quantities and the tree entropy, making it possible to characterize the positivity of all entropy invariants by
the same local combinatorial condition on the defining matrix.
\end{remark}

Theorem~\ref{thm:positive-characterization} completely characterizes the positivity of the entropy quantities associated with hom Markov tree shifts. Several natural questions remain open. First, can the tree entropy $h_T(T_M)$, the surface entropy $h_S(T_M)$, and the hidden entropy $h_H(T_M)$ be computed explicitly, or effectively, from the defining matrix $M$? Second, what are the possible relations between $h_S(T_M)$ and $h_H(T_M)$? Finally, how are these entropy quantities related to dynamical properties such as transitivity, topological mixing, and stronger mixing properties? A better understanding of these questions may lead to a finer classification of hom Markov tree shifts.

\section{Ray projections}\label{sec6}
In the previous sections, we studied level projections, whose symbolic structure can be considerably more complicated than that of classical one-dimensional subshifts. We now turn to projections onto individual
rays. Unlike level projections, ray projections inherit a much stronger one-dimensional structure, allowing classical results from symbolic dynamics to be applied. A \emph{ray} $P$ is a subset of $\Sigma^*$ of the form
\[
P=\left\{\epsilon, i_1, i_1i_2, ...\right\}=\left\{p_0, p_1, p_2, ...\right\},
\]
where $i_n\in\Sigma $ and $p_0=\epsilon$, $p_n=i_1\cdots i_n $ for all $n\geq 1$. Let $T$ be a tree shift. A \emph{projected system} of $T$ onto the ray $P$ is defined by 
\[
\pi_P(T)=\overline{\left\{t|_P :t\in T \right\}}.
\]
If $P=\{\epsilon, i, i^2, ... \}$ for some $i\in\Sigma$, then we simply write $\pi_i(T)$ instead of $\pi_P(T)$. It is straightforward to verify that $\pi_P(T)$ is a subshift of $A^{\mathbb N}$.

The following theorem shows that every ray projection of a tree shift of finite type is a one-dimensional sofic shift.

\begin{theorem}\label{thm ray1}
Let $T\subseteq A^{\Sigma^*}$ be a TSFT. Then, for every
$i\in\Sigma$, the projected system $\pi_i(T)\subseteq A^\mathbb N$ is a sofic shift.
\end{theorem}

Assume that $\pi_i(T)$ is irreducible, and let $\mathcal F_i$ denote its right Fischer cover \cite[Section 3.3]{LM-1995} with adjacency matrix $M_i$. The following two theorems characterize the mixing property and the entropy of $\pi_i(T)$ in terms of $M_i$.

\begin{theorem}\label{thm ray2}
The following are equivalent.
\begin{enumerate}
\item $\pi_i(T)$ is topologically mixing.
\item $M_i$ is primitive.
\end{enumerate}
\end{theorem}

The entropy of $\pi_i(T)$ can also be computed from the Perron
eigenvalue of $M_i$.

\begin{theorem}\label{thm ray3}
Assume that $\pi_i(T)$ is irreducible. Then $h(\pi_i(T))= \log\rho(M_i)$, where $\rho(M_i)$ denotes the Perron eigenvalue of $M_i$.
\end{theorem}

The following example shows that irreducibility alone does not imply topologically mixing.

\begin{example}
Let $\Sigma=\{0,1\}$ and $A=\{a,b\}$.
Consider the hom Markov tree-shift $T_M$, where $M=$01,10. For the ray $P=\{\epsilon,0,00,\ldots\}$, the projected system is
\[
\pi_0(T_M)
=
\{(ab)^\infty , (ba)^\infty\}.
\]
Its Fischer cover has adjacency matrix $M_0=$01,10. The matrix $M_0$ is irreducible but not primitive. Hence
$\pi_0(T_M)$ is irreducible but not topologically mixing. Moreover,
\[
h(\pi_0(T_M))
=
\log\rho(M_0)
=
0.
\]
This example shows that an irreducible ray projection need not be topologically mixing.
\end{example}
By contrast, the next example illustrates the mixing case.
\begin{example}
Let $\Sigma=\{0,1\}$ and $A=\{a,b\}$.
Consider the hom Markov tree-shift $T_M$, where $M=$11,11. Then
\[
\pi_0(T_M)
=
\{a,b\}^{\mathbb N},
\]
the full one-sided $2$-shift. Its Fischer cover consists of a single state with two loops labelled $a$ and $b$, and hence its adjacency matrix is $M_0=$2. Since $M_0$ is primitive, $\pi_0(T_M)$ is topologically mixing.
Furthermore,
\[
h(\pi_0(T_M))=\log\rho(M_0)=\log 2.
\]
This example illustrates the entropy formula
$h(\pi_i(T))=\log\rho(M_i)$.
\end{example}

\begin{remark}
A ray projection of a TSFT need not be irreducible. For example, let $M=$11,01. Then
\[
\pi_0(T_M)
=
\{a^\infty\}
\cup
\{a^n b^\infty:n\ge0\}.
\]
Hence $\pi_0(T_M)$ is sofic but not irreducible. The preceding examples show that ray projections may be reducible,irreducible but non-mixing, or topologically mixing. Whenever they are irreducible, both their mixing property and entropy are completely determined by the adjacency matrix of the Fischer cover.
\end{remark}

\begin{remark}
Unlike level projections, ray projections exhibit a much stronger structural rigidity. The main difficulty is that projecting a tree onto a ray destroys most of the branching information. The key observation is that, for tree shifts of finite type, the remaining information can still be encoded by a finite labelled graph. Consequently, every ray projection is sofic, whereas level projected systems may fail to be sofic even under transitivity, as shown in Theorem~\ref{Thm2.9}.
\end{remark}

\section{Proofs}\label{secproof}
This section contains the proofs of the results stated in Sections \ref{sec2} and \ref{sec6}. For the reader's convenience, the proofs are organized according to the
structure of the paper. 

\subsection{Proofs of Section \ref{sec3}}\label{pf2.2}
This subsection proves the transitivity criterion and the rigidity theorem for projected systems of hom Markov tree shifts.
\begin{proof}[Proof of Theorem \ref{Thm3.1}]
We prove $(2)\Rightarrow(1)\Rightarrow(3)\Rightarrow(2)$.
\item[$(2)\Rightarrow(1)$.]
This is immediate. Indeed, if $N(u,v)$ has bounded gaps for every $u,v\in L(\pi(T_M))$, then $N(u,v)\neq\emptyset$. Hence there exist $n\ge0$ and $w\in A^n$ such that $uwv\in L(\pi(T_M))$. Thus $\pi(T_M)$ is transitive.

\item[$(1)\Rightarrow(3)$.]
We first show that every symbol in $A$ belongs to $L(\pi(T_M))$. Fix $a\in A$ and $n\ge0$. Since $M$ has no zero columns, there exists
$a_{-1}\in A$ such that $M_{a_{-1},a}>0$. Inductively, choose
$a_{-j}\in A$ such that $M_{a_{-j},a_{-(j-1)}}>0$ for
$1\le j\le n$. Since $M$ has no zero rows, we may also choose symbols
$a_1,a_2,\ldots$ such that $M_{a_j,a_{j+1}}>0$ for all $j\ge0$, where
$a_0=a$.

Define a tree $t\in A^{\Sigma^*}$ by assigning the same symbol to every
vertex on each level: set $t(v)=a_{-j}$ for $v\in\Sigma^{n-j}$,
$0\le j\le n$, and set $t(v)=a_j$ for $v\in\Sigma^{n+j}$,
$j\ge0$. Then every parent-child pair in $t$ is allowed by $M$, and
hence $t\in T_M$. In particular, $t|_{\Sigma^n}=a^{|\Sigma^n|}$.
Since $|\Sigma|=d$, this means that $a^{d^n}$ occurs as a level word of a tree in $T_M$. As $n$ is arbitrary, $a^\infty\in\pi(T_M)$. Therefore $a\in L(\pi(T_M))$ for every $a\in A$.

Now let $a,b\in A$. Since $\pi(T_M)$ is transitive and
$a,b\in L(\pi(T_M))$, there exist $n\geq 0$ and $w\in A^n$ such that $awb\in L(\pi(T_M))$. By the definition of the projected system, there exist $k\ge0$ and $t\in T_M$ such that $awb$ occurs as a subword of $t|_{\Sigma^k}$. Let $c=t(\epsilon)$. Since $a$ and $b$ both occur in the level word $t|_{\Sigma^k}$, there exist vertices $x,y\in\Sigma^k$ such that $t(x)=a$ and $t(y)=b$. Since $t\in T_M$, the labels along the paths from $\epsilon$ to $x$ and from $\epsilon$ to $y$ are admissible. Therefore there are admissible paths of length $k$ from $c$ to $a$ and
from $c$ to $b$. Equivalently, $(M^k)_{c,a}>0$ and $(M^k)_{c,b}>0$. This proves (3).

\item[$(3)\Rightarrow(2)$.]
Let $u,v\in L(\pi(T_M))$. Since $u,v\in L(\pi(T_M))$, there exist trees $t_u,t_v\in T_M$ and integers $m,n\ge0$ such that
$u$ occurs in $t_u|_{\Sigma^m}$ and $v$ occurs in $t_v|_{\Sigma^n}$. Without loss of generality, assume that $m\ge n$. We first lift the occurrence of $v$ to level $m$.

Let $s=t_v(\epsilon)$. Since $M$ has no zero columns, there exists $a_{-1}\in A$ such that $M_{a_{-1},s}>0$.
Inductively, choose symbols $a_{-j}\in A$ satisfying
$M_{a_{-j},a_{-(j-1)}}>0$ for $1\le j\le m-n$, where $a_0=s$.

Define a tree $\widetilde t_v\in A^{\Sigma^*}$ by
\[
\widetilde t_v(x)
=
a_{-(m-n-\ell)}
\qquad
(x\in\Sigma^\ell,\ 0\le \ell\le m-n),
\]
and
\[
\widetilde t_v(xy)
=
t_v(y)
\qquad
(x\in\Sigma^{m-n},\ y\in\Sigma^*).
\]
Then every parent-child transition in $\widetilde t_v$ is admissible, so $\widetilde t_v\in T_M$. Moreover, $v$ occurs in $\widetilde t_v|_{\Sigma^m}$. Replacing $t_v$ by $\widetilde t_v$, we may assume that both $u$ and
$v$ occur on level $h=m$.

Let $a=t_u(\epsilon)$ and $b=\widetilde t_v(\epsilon)$. By (3), there exist $c\in A$ and $k\ge0$ such that $(M^k)_{c,a}>0$ and $(M^k)_{c,b}>0$. Choose admissible paths
\[
c=a_0,a_1,\ldots,a_k=a
\]
and
\[
c=b_0,b_1,\ldots,b_k=b
\]
such that
\[
M_{a_i,a_{i+1}}>0,
\qquad
M_{b_i,b_{i+1}}>0,
\qquad
0\le i\le k-1.
\]
Construct a complete admissible subtree rooted at $c$ by placing $a_i$ on the leftmost branch $0^i$ and $b_i$ on the rightmost branch $(d-1)^i$. Fill all remaining vertices recursively using the assumption that $M$ has no zero rows. Then the leftmost vertex on level $k$ is labelled by $a$ and the rightmost vertex on level $k$ is labelled by $b$. Attach a copy of the subtree containing $u$ below the vertex $0^k$ and a copy of the subtree containing $v$ below the vertex $(d-1)^k$. Again fill all remaining branches arbitrarily using the assumption that $M$ has no zero rows.

Let $P$ denote the word appearing on the lowest level of the resulting subtree. By construction,
\[
P=P_1uw_0vP_2
\]
for some words $P_1,w_0,P_2\in A^*$. Let $c$ be the symbol at the root of this subtree. Since $M$ has no zero columns, there exists $r_1\in A$ such that $M_{r_1,c}>0$. Placing $d$ copies of the above subtree below a vertex labelled $r_1$ produces a subtree whose lowest level contains the block $P^d$.

Iterating this construction, for every $N\ge1$ we obtain a finite
admissible subtree whose lowest level contains the block $P^{d^N}$. Since $M$ has no zero rows, each such subtree extends to a tree in $T_M$. Hence, for every $N\ge1$, the word $P^{d^N}$ occurs in some level word of a tree in $T_M$. Therefore the periodic point $P^\infty$ belongs to $\pi(T_M)$, since every finite subword of $P^\infty$ is
contained in $P^N$ for some $N\ge1$. Consequently,
\[
P^N=(P_1uw_0vP_2)^N\in L(\pi(T_M))
\qquad
(N\ge1).
\]
For every $N\ge2$, the word
\[
uw_0v(P_2P_1uw_0v)^{N-2}
\]
is a subword of $P^N$. Indeed, this subword starts at the occurrence of $u$ in the first copy of $P$ and ends at the occurrence of $v$ in the last copy of $P$. Hence
\[
uw_0v(P_2P_1uw_0v)^{N-2}
\in L(\pi(T_M)).
\]
Therefore
\[
|w_0v(P_2P_1uw_0v)^{N-2}|-|v|
=
|w_0v|+(N-2)|P|-|v|
\in N(u,v)
\]
for every $N\ge2$.

Thus $N(u,v)$ contains the arithmetic progression
\[
\{|w_0|+m|P|:m\ge0\}.
\]
In particular, the gap between consecutive elements of this arithmetic progression is $|P|$. Therefore $N(u,v)$ has bounded gaps. This proves $(2)$.
\end{proof}

We now turn to prove the main result. The proof of Theorem~\ref{thm:mixing-dichotomy} uses the following elementary observation.

\begin{lemma}\label{lem:transitive-L2-full}
Under the assumptions of Theorem~\ref{thm:mixing-dichotomy}, we have $A^2\subseteq L(\pi(T_M))$.
\end{lemma}

\begin{proof}[Proof of Lemma \ref{lem:transitive-L2-full}]
Let $a,b\in A$. Since $\pi(T_M)$ is transitive, Theorem~\ref{Thm3.1}
implies that there exist $c\in A$ and $k\ge0$ such that
$(M^k)_{c,a}>0$ and $(M^k)_{c,b}>0$. Hence there exist admissible paths
\[
c= a_0, a_1, \ldots, a_k=a \quad\mbox{ and }\quad
c= b_0, b_1, \ldots, b_k=b\]
such that $M_{a_i,a_{i+1}}=1$ and $M_{b_i,b_{i+1}}=1$ for
$0\le i\le k-1$.

We construct a point $x\in\pi(T_M)$ such that $ab\in L(x)$.
For each $N\ge1$, define a tree $t^{(N)}\in A^{\Sigma^*}$ as follows.
First, set $t^{(N)}(v)=c$ for every $v\in\Sigma^N$.
Using the fact that $M$ has no zero columns, extend this assignment
upward from level $N$ to the root so that all parent-child transitions
are admissible.

Next, for every $v\in\Sigma^N$, define
\[
t^{(N)}(v0v')=a_i
\qquad
\text{whenever } v'\in\Sigma^{i-1},\ 1\le i\le k,
\]
and for every $j\in \Sigma\setminus \{0\}$,
\[
t^{(N)}(vjv')=b_i
\qquad
\text{whenever } v'\in\Sigma^{i-1},\ 1\le i\le k.
\]
Finally, fill all remaining descendants using the fact that $M$ has no
zero rows. Then $t^{(N)}\in T_M$, and
$t^{(N)}|_{\Sigma^{N+k}}
=(a^{d^{k-1}}b^{(d-1)d^{k-1}})^{d^N}$.

Let $P=a^{d^{k-1}}b^{(d-1)d^{k-1}}$ and define $x=P^\infty$.
We claim that $x\in\pi(T_M)$. Let $u\in L(x)$ and set $n=|u|$. Since $x=P^\infty$, the word $u$ is a
subword of $P^n$. Choose $N\ge n$. Since
$t^{(N)}|_{\Sigma^{N+k}}=P^{d^N}$, the word $P^n$, and hence $u$, occurs as a subword of a level word of a tree in $T_M$. Thus $u\in L(\pi(T_M))$. Since $u$ was arbitrary, it follows that $x\in\pi(T_M)$. Clearly, $ab\in L(x)$. Hence $ab\in L(\pi(T_M))$.
Since $a,b\in A$ were arbitrary, we conclude that
$A^2\subseteq L(\pi(T_M))$.
\end{proof}

We are now in a position to prove the first main result.

\begin{proof}[Proof of Theorem \ref{thm:mixing-dichotomy}]
We prove $(4)\Rightarrow(3)\Rightarrow(1)\Rightarrow(4)$ and $(3)\Rightarrow(2)\Rightarrow(4)$.
\item[$(4)\Rightarrow(3)\Rightarrow(1)$.]
We claim that for every $n\ge1$ and every word $u\in A^n$, there exists a tree $t_u\in T_M$ such that $u$ appears as a subword of $t_u|_{\Sigma^m}$ for some $m\ge0$.

Let $u\in A^n$. Choose $m\ge1$ such that $d^m\ge n$, and extend $u$ arbitrarily to a word $\widetilde u\in A^{d^m}$. We construct a tree $t_u\in A^{\Sigma^*}$ satisfying
\[
t_u|_{\Sigma^m}=\widetilde u.
\]

Starting from the first symbol of $\widetilde u$, partition $\widetilde u$ into consecutive blocks of length $d$, namely
\[
(\widetilde u_1,\ldots,\widetilde u_d),
(\widetilde u_{d+1},\ldots,\widetilde u_{2d}),
\ldots,
(\widetilde u_{d^m-d+1},\ldots,\widetilde u_{d^m}).
\]
Each block corresponds to the labels of the $d$ children of a vertex on level $m-1$.

By (4), each block admits a common predecessor. Choosing one such predecessor for every block produces a word of length $d^{m-1}$. Repeating this procedure inductively, we obtain words of lengths $d^{m-2}, \ldots, d, 1$, and eventually arrive at a single symbol, which serves as the label of the root. Thus $t_u$ has been defined on $\Delta_m$ and satisfies $t_u|_{\Sigma^m}=\widetilde u$.

Since $M$ has no zero rows, we may recursively define the labels on $\Sigma^{m+i}$ for $i\geq 1$ so that every parent-child pair is admissible. It is straightforward to verify that $t_u\in T_M$. In particular, $u$ appears as a subword of $t_u|_{\Sigma^m}$.

Now let $x\in A^{\mathbb N}$. Every finite subword of $x$ is a word over $A$, and hence, by the claim above, appears as a subword of $t_u|_{\Sigma^m}$ for some tree $t_u\in T_M$ and some $m\ge0$. By the definition of the projected system, this implies that $x\in\pi(T_M)$. Therefore $A^{\mathbb N}\subseteq\pi(T_M)$. Since the reverse inclusion is immediate, we conclude that
\[
\pi(T_M)=A^{\mathbb N}.
\]

In particular, $\pi(T_M)$ is topologically mixing.

\item[$(1)\Rightarrow(4)$.]
We first claim that for every $a,b\in A$, there exists $c\in A$ such that
\[
M_{c,a}=M_{c,b}=1.
\]
We argue by contradiction. Assume that $\pi(T_M)$ is topologically mixing, and suppose that {\rm(4)} fails. Then there exist $a,b\in A$ such that
\[
M_{c,a}\neq1
\quad\text{or}\quad
M_{c,b}\neq1,
\qquad
\forall\,c\in A.
\]
Equivalently, no symbol in $A$ is a common predecessor of $a$ and $b$. By Lemma~\ref{lem:transitive-L2-full}, every word of length two belongs to $L(\pi(T_M))$. In particular,
\[
ab\in L(\pi(T_M)).
\]
Let $ab$ occur in a level word. Since $a$ and $b$ admit no common predecessor, they cannot belong to the same $d$-block, where each $d$-block consists of the labels of the $d$ children of a single vertex. Hence every occurrence of $ab$ must cross the boundary between two consecutive $d$-blocks. Consequently, every occurrence of $ab$ starts in the same residue class modulo $d$. Now suppose that
\[
abwab\in L(\pi(T_M)).
\]
Then the two occurrences of $ab$ have the same alignment with respect to the $d$-block decomposition. Therefore the distance between their starting positions is divisible by $d$. Since this distance is
\[
|ab|+|w|=2+|w|,
\]
we obtain
\[
|w|
\equiv
-2
\pmod d.
\]
Hence
\[
N(ab,ab)
\subseteq
\{n\ge0:n\equiv -2\pmod d\},
\]
which does not contain all sufficiently large integers. This contradicts the assumption that $\pi(T_M)$ is topologically mixing. Therefore the claim holds.

We now prove that (1) and the claim implies (4). Assume that every pair of symbols admits a common predecessor. We prove, by induction on $k$, that for every $2\le k\le d$ and every $a_1,\ldots,a_k\in A$, there exists $b\in A$ such that
\[
M_{b,a_i}=1,\qquad 1\le i\le k.
\]
The assertion is true for $k=2$ by the claim.

Assume that the assertion holds for some $k$ with $2\le k<d$. We prove it for $k+1$. Suppose, to the contrary, that there exist $a_1,\ldots,a_{k+1}\in A$ such that no symbol $b\in A$ satisfies 
\[
M_{b,a_i}=1,\qquad 1\le i\le k+1.
\]
By the induction hypothesis, there exists $b_1\in A$ such that
\[
M_{b_1,a_i}=1,\qquad 1\le i\le k.
\]
Similarly, there exists $b_2\in A$ such that
\[
M_{b_2,a_{k+1}}=1
\quad\text{and}\quad
M_{b_2,a_i}=1,\qquad 1\le i\le k-1.
\]
By the claim, the symbols $b_1$ and $b_2$ admit a common predecessor. Hence the word
\[
u=
a_1\cdots a_k a_{k+1}a_1\cdots a_{k-1}
\]
belongs to $L(\pi(T_M))$. Indeed, one may place $b_1$ and $b_2$ as two consecutive children of a common predecessor, put $a_1,\ldots,a_k$ below $b_1$, and put
$a_{k+1},a_1,\ldots,a_{k-1}$ below $b_2$. The remaining children are filled using the assumption that $M$ has no zero rows.

We claim that every occurrence of $u$ in a level word has a unique possible alignment with respect to the decomposition of the level into $d$-blocks, namely the cut between two consecutive $d$-blocks must occur between $a_k$ and $a_{k+1}$. To see this, suppose that an occurrence of
$u$ is cut into two parts of lengths $r$ and $2k-r$, where
$1\le r\le 2k-1$. Since $k<d$, each of these two parts can be contained in one $d$-block. If $r=k$, the cut is precisely between $a_k$ and $a_{k+1}$. If $r<k$, then the right part contains the symbols
\[
a_{r+1},\ldots,a_k,a_{k+1},a_1,\ldots,a_{k-1},
\]
and hence contains all of $a_1,\ldots,a_{k+1}$. If $r>k$, then the left part contains
\[
a_1,\ldots,a_k,a_{k+1},
\]
and again contains all of $a_1,\ldots,a_{k+1}$.

Here we use essentially that $T_M$ is a hom Markov tree-shift: the local rule depends only on whether a parent symbol is allowed to produce each of the symbols appearing among its children, and not on the order of these children. Thus, if a single $d$-block contains all symbols
$a_1,\ldots,a_{k+1}$, then the parent of that $d$-block is a common predecessor of $a_1,\ldots,a_{k+1}$, contradicting our choice of these symbols. Therefore the only possible cut is the one with $r=k$. Consequently, all occurrences of $u$ in level words start in the same residue class modulo $d$. Hence, if
\[
u w u\in L(\pi(T_M)),
\]
then the distance between the starting positions of the two occurrences of $u$ is divisible by $d$. This distance is $|u|+|w|$. Since
\[
|u|=2k,
\]
we obtain
\[
|w|\equiv -2k \pmod d.
\]
Therefore
\[
N(u,u)\subseteq
\{n\ge0:n\equiv -2k \pmod d\}.
\]
This set does not contain all sufficiently large integers, contradicting the topologically mixing of $\pi(T_M)$. Hence our supposition was false, and every $(k+1)$-tuple of symbols admits a common predecessor.

By induction, every $d$-tuple of symbols admits a common predecessor. This proves (4).

\item[$(3)\Rightarrow(2)\Rightarrow(4)$.]
Since the full shift is a SFT, $(3)\Rightarrow(2)$ is immediate. It remains to show that $(2)\Rightarrow(4)$. We prove the contrapositive. Assume that (4) fails. Then there
exists a $d$-tuple
\[
(a_1,\ldots,a_d)\in A^d
\]
which admits no common predecessor. Among all such $d$-tuples, choose
one for which the number of distinct symbols is minimal. Let
\[
k=\left|\{a_1,\ldots,a_d\}\right|.
\]
Since $M$ has no zero columns, we have $k\ge2$. Moreover, by the
minimality of $k$, every collection of $k-1$ distinct symbols admits a
common predecessor.

We first consider the case $k=2$. Write the two distinct symbols as
$a,b\in A$. Since $a$ and $b$ have no common predecessor, every
occurrence of $ab$ and every occurrence of $ba$ in a level word must
cross the boundary between two consecutive $d$-blocks. Hence all such
occurrences start in the same residue class modulo $d$.

For every $i\ge1$, define
\[
u_i:=ab\,b^{di-1}\,ba.
\]
We claim that $u_i\notin L(\pi(T_M))$. Indeed, if $u_i$ occurred in some
level word, then the two occurrences of the bad pairs $ab$ and $ba$
would have to start in the same residue class modulo $d$. However, the
distance between their starting positions is
\[
|ab\,b^{di-1}|=di+1,
\]
which is not divisible by $d$. This is impossible. Therefore
\[
u_i\notin L(\pi(T_M)).
\]

We next show that each $u_i$ is minimal forbidden. Since
$L(\pi(T_M))$ is factorial, it suffices to show that the prefix and
suffix of $u_i$ of length $|u_i|-1$ are admissible. These two words are
\[
ab^{di+1}
\qquad\text{and}\qquad
b^{di+1}a.
\]
Thus it is enough to prove that
\[
ab^m,\ b^m a\in L(\pi(T_M))
\qquad
\text{for every }m\ge0.
\]

Fix $m\ge0$. Since $\pi(T_M)$ is transitive, Theorem~\ref{Thm3.1}
implies that there exist $c\in A$ and $\ell\ge0$ such that
\[
(M^\ell)_{c,a}>0
\qquad\text{and}\qquad
(M^\ell)_{c,b}>0.
\]
Hence there exist admissible paths
\[
c=a_0,a_1,\ldots,a_\ell=a
\]
and
\[
c=b_0,b_1,\ldots,b_\ell=b
\]
such that
\[
M_{a_j,a_{j+1}}=1,
\qquad
M_{b_j,b_{j+1}}=1,
\qquad 0\le j\le \ell-1.
\]
Since $M$ has no zero columns, choose symbols
$a_{-m},a_{-m+1},\ldots,a_{-1}$ such that
\[
M_{a_j,a_{j+1}}=1,
\qquad -m\le j\le -1.
\]

Define $t_m\in A^{\Sigma^*}$ as follows. Put
\[
t_m(v)=a_{-m+r}
\qquad
(v\in\Sigma^r,\ 0\le r\le m).
\]
Below the child indexed by $0$, follow the path from $c$ to $a$:
\[
t_m(0v)=a_j
\qquad
(v\in\Sigma^{m+j},\ 1\le j\le \ell).
\]
For every $q\in\Sigma\setminus\{0\}$, follow the path from $c$ to $b$:
\[
t_m(qv)=b_j
\qquad
(v\in\Sigma^{m+j},\ 1\le j\le \ell).
\]
Finally, fill all remaining descendants using the fact that $M$ has no
zero rows. Then $t_m\in T_M$ and
\[
t_m|_{\Sigma^{m+\ell}}
=
a^{d^{m+\ell-1}}b^{(d-1)d^{m+\ell-1}}.
\]
As in the proof of Theorem~\ref{Thm3.1}, one can construct arbitrarily
many consecutive copies of
\[
P_m:=a^{d^{m+\ell-1}}b^{(d-1)d^{m+\ell-1}}.
\]
Hence
\[
P_m^\infty\in \pi(T_M).
\]
Since $d^{m+\ell-1}\ge m$ and $(d-1)d^{m+\ell-1}\ge m$, it follows that
\[
ab^m,\ b^m a\in L(\pi(T_M)).
\]
Therefore the prefix and suffix of $u_i$ of length $|u_i|-1$ are
admissible. Thus each $u_i$ is a minimal forbidden word. Since
\[
|u_i|=di+3\to\infty,
\]
the set of minimal forbidden words of $\pi(T_M)$ has unbounded lengths.
Therefore $\pi(T_M)$ is not a shift of finite type.

It remains to consider the case $k\ge3$. After relabeling the distinct
symbols in the chosen counterexample, write them as
\[
a_1,\ldots,a_k.
\]
Define
\[
U=
a_1a_2\cdots a_{k-1}a_ka_1a_2\cdots a_{k-2}.
\]
For every $i\ge1$, define
\[
U_i
=
U
(a_{k-2})^{d-k+1+di}
(a_1)^{d-k+2}
U.
\]

The key observation is that every occurrence of $U$ has the same
alignment with respect to the decomposition into consecutive
$d$-blocks. Indeed, the only possible cut is between $a_{k-1}$ and
$a_k$. If the cut were placed elsewhere, then one of the two
$d$-blocks intersecting the occurrence of $U$ would contain every symbol
in
\[
\{a_1,\ldots,a_k\}.
\]
Since $T_M$ is a hom Markov tree-shift, the order of the children is
irrelevant. Hence the parent of this $d$-block would be a common
predecessor of $a_1,\ldots,a_k$, contradicting the choice of the
counterexample. Thus the only admissible cut is between $a_{k-1}$ and $a_k$, namely,
\[
a_1\cdots a_{k-1}\mid a_ka_1\cdots a_{k-2}.
\]

We now show that
\[
U_i\notin L(\pi(T_M)).
\]
Suppose, to the contrary, that $U_i$ occurs in some level word. The
first occurrence of $U$ forces the unique alignment described above.
Since
\[
|U|=2k-2,
\]
we have
\[
|U_i|
=
2(2k-2)+(d-k+1+di)+(d-k+2)
=
2k+2d-1+di.
\]
Hence
\[
|U_i|-(k-1)
=
k+2d+di
\equiv k
\pmod d.
\]
Therefore the last $k$ symbols of the final occurrence of $U$ lie in a
single $d$-block. These symbols are precisely
\[
a_{k-1}a_ka_1\cdots a_{k-2},
\]
which contain every symbol in $\{a_1,\ldots,a_k\}$. Again by the hom
property, the parent of this $d$-block would be a common predecessor of
$a_1,\ldots,a_k$, a contradiction. Hence
\[
U_i\notin L(\pi(T_M)).
\]

It remains to prove that $U_i$ is minimal forbidden. Since
$L(\pi(T_M))$ is factorial, it suffices to prove that the prefix and
suffix of $U_i$ of length $|U_i|-1$ belong to $L(\pi(T_M))$.

The prefix of $U_i$ of length $|U_i|-1$ is obtained by deleting the last
symbol of the final occurrence of $U$. With respect to the forced
alignment, every $d$-block appearing in this prefix contains at most
$k-1$ distinct symbols from $\{a_1,\ldots,a_k\}$. By the minimality of
$k$, each such collection admits a common predecessor. Hence we may
choose a predecessor for every $d$-block and lift the prefix one level
up. Repeating this construction finitely many times, and then filling
all remaining descendants using the fact that $M$ has no zero rows, we
obtain a tree in $T_M$ whose level word contains this prefix. Therefore
the prefix belongs to $L(\pi(T_M))$.

The same argument applies to the suffix of $U_i$ of length $|U_i|-1$:
after deleting the first symbol of the initial occurrence of $U$, every
$d$-block contains at most $k-1$ distinct symbols, and hence admits a
common predecessor. Thus the suffix also belongs to $L(\pi(T_M))$.

Therefore every proper subword of $U_i$ belongs to $L(\pi(T_M))$, and so
$U_i$ is a minimal forbidden word. Since
\[
|U_i|=2k+2d-1+di\to\infty,
\]
the set of minimal forbidden words of $\pi(T_M)$ has unbounded lengths.
Thus $\pi(T_M)$ is not a shift of finite type.

In both cases, the failure of (4) implies that $\pi(T_M)$ is not an SFT. This proves the contrapositive, and hence (2) implies (4).
\end{proof}

\subsection{Proofs of Section \ref{sec4}}\label{pf 2.3}
This subsection establishes the finite alignment criterion for soficity and proves the existence of projected systems that are sofic but not shifts of finite type.
\begin{proof}[Proof of Theorem \ref{thm:finite-alignment}]
For each $1\le i\le s$, construct a finite labeled graph $G_i$ as follows. Begin with a vertex $v_i$. For each word $d\in D_i$, attach to $v_i$ a directed cycle whose edge labels, read consecutively, form the word $d$. Let $G=\sqcup_{i=1}^sG_i$. We claim that the collection of labels of finite paths in $G$ is exactly the set of all finite subwords of words in $L_0$. Indeed, every finite path in $G$ is contained in one connected component, say $G_i$, and is therefore a subpath of a concatenation of
cycles corresponding to words in $D_i$. Hence its label is a subword of a word in $D_i^*$. Conversely, let $u$ be a subword of a word in $D_i^*$. Since every word
in $D_i^*$ is obtained by concatenating words from $D_i$, the word $u$ appears along a finite subpath of the corresponding concatenation of cycles in $G_i$. Hence $u$ labels a finite path in $G$. Therefore the language presented by $G$ is exactly $L(X)$. Hence $G$ is a finite labeled graph presentation of $X$, and so $X$ is sofic.
\end{proof}

\begin{proof}[Proof of Corollary \ref{cor:finite-alignment}]
By Theorem~\ref{thm:finite-alignment}, $X$ is sofic. Since a subshift is an SFT if and only if its minimal forbidden words have bounded lengths,
the conclusion follows immediately.
\end{proof}

\begin{proof}[Proof of Theorem \ref{ex:sofic-not-sft}]
We construct an explicit example. Let $|\Sigma|=2$, $A=\{0,1,2\}$ and $M$ be 001,100,011. For $a\in A$, let $W_n(a)$ denote the collection of words appearing on
level $n$ among configurations in $T_M$ whose root is labeled by $a$.
Since
\[
0\to2,\qquad
1\to0,\qquad
2\to1,2,
\]
we have
\[
W_{n+1}(0)=W_n(2)^2,\quad
W_{n+1}(1)=W_n(0)^2,\quad
W_{n+1}(2)=\bigl(W_n(1)\cup W_n(2)\bigr)^2.
\]

Set
\[
D=\{00,11,12,21,22\}.
\]

A direct computation gives
\[
W_1(0)=\{22\},\qquad
W_1(1)=\{00\},\qquad
W_1(2)=D\setminus \{00\} .
\]
Hence
\[
W_2(2)=D^2,\qquad
W_3(0)=D^4,\qquad
W_4(1)=D^8.
\]
Since $W_3(2)\supseteq D^4$, we obtain $W_5(2)=D^{16}$. By induction,
\[
W_{3m}(0)=D^{2^{3m-1}},\qquad
W_{3m+1}(1)=D^{2^{3m}},\qquad
W_{3m+2}(2)=D^{2^{3m+1}}
\]
for every $m\ge1$. Consequently, every finite subword of a word in $D^*$ appears in some level word of $T_M$. Conversely, every level word belongs to $D^*$. Indeed, this is true for
$n=1$, since
\[
W_1(0)\cup W_1(1)\cup W_1(2)=D.
\]
Assume that $W_n(a)\subseteq D^*$ for every $a\in A$. Then
\[
W_{n+1}(0)=W_n(2)^2,\quad
W_{n+1}(1)=W_n(0)^2,\quad
W_{n+1}(2)=\bigl(W_n(1)\cup W_n(2)\bigr)^2
\]
are all contained in $D^*$. Hence every level word belongs to $D^*$. Therefore, a finite word belongs to $L(\pi(T_M))$ if and only if it is a subword of a word in $D^*$. By
Theorem~\ref{thm:finite-alignment}, $\pi(T_M)$ is sofic.

We next show that $\pi(T_M)$ is not an SFT. For each $k\ge0$, define
\[
u_k:=0\,1^{2k+1}\,0.
\]
First, we prove that $u_k\notin L(\pi(T_M))$. Suppose, to the contrary, that $u_k$ is a subword of a word in $D^*$. Since every word in $D^*$ is obtained by concatenating words in $D$, the initial symbol $0$ of $u_k$ is either the first or the second symbol of a block in $D$. If the initial $0$ is the first symbol of a block, then the following symbol $1$ forces the block $01$, contradicting $01\notin D$. If the initial $0$ is the second symbol of a block, then the block $1^{2k+1}$ has odd length, so its last symbol must be paired with the final $0$, producing the block $10$, contradicting $10\notin D$. Therefore $u_k\notin L(\pi(T_M))$. Next, we prove that every proper subword of $u_k$ belongs to $L(\pi(T_M))$. Every proper
subword of $u_k$ is a subword of one of
\[
1^m,\qquad
01^m,\qquad
1^m0,
\]
where $m\ge0$. Choosing $r$ sufficiently large,
\[
(11)^r,\qquad
00(11)^r,\qquad
(11)^r00
\]
all belong to $D^*$. Hence $1^m, 01^m, 1^m0 \in L(\pi(T_M))$. Therefore every proper subword of $u_k$
belongs to $L(\pi(T_M))$, and thus $u_k$ is a minimal forbidden word. Finally, the family $\{u_k\}_{k\ge0}$ forms an infinite collection of minimal forbidden words whose lengths tend to infinity. Therefore, by Corollary~\ref{cor:finite-alignment},
$\pi(T_M)$ is sofic but not a shift of finite type. This completes the proof.
\end{proof}

\begin{lemma}\label{lem:periodic}
Let \(u\) be a level word of \(T_M\). Then
\[
u^\infty\in\pi(T_M).
\]
In particular,
\[
u\in L(\pi(T_M)).
\]
\end{lemma}

\begin{proof}
Let $u\in T_{\Sigma^n}$, and choose a tree $t\in T_M$ whose level-$n$ word is $u$. Let $a=t(\epsilon)$ denote the label of its root. Since $M$ has no zero columns, for every $r\ge1$ there exist symbols $a_0,a_1,\ldots,a_r$ such that $a_r=a$ and
\[
M_{a_i,a_{i+1}}=1
\qquad\text{for }0\le i<r.
\]
Construct a finite labeled tree by labeling every vertex at level $i$
with the symbol $a_i$ for $0\le i\le r$, and then attaching a copy of
$t$ below every vertex at level $r$. Every parent-child pair in the
resulting tree satisfies the transition matrix $M$, and therefore the
constructed tree belongs to $T_M$. Its level-$(r+n)$ word is $u^{d^r}$. Since $r$ is arbitrary, level words containing arbitrarily long powers
of $u$ exist. Hence every finite subword of the periodic point
$u^\infty$ appears in some level word of $T_M$. Therefore
$u^\infty\in\pi(T_M)$, and thus $u$ belongs to the language of
$\pi(T_M)$.
\end{proof}

\begin{proof}[Proof of Theorem~\ref{Thm2.9}]
Let \(|\Sigma|=2\), let \(A=\{0,1,2\}\), and $M$ be 011 001 100. We shall prove that \(\pi(T_M)\) is transitive but not sofic. First, observe that $M^5>0$. Thus, condition~(3) of Theorem~\ref{Thm3.1} is satisfied, and hence \(\pi(T_M)\) is transitive. 

It remains to prove that \(\pi(T_M)\) is not sofic. For \(a,b\in A\),
define the set of their common predecessors by
\[
\operatorname{Pred}(ab)
 :=
 \{c\in A:M_{c,a}=M_{c,b}=1\}.
\]
A direct computation gives
\[
\begin{aligned}
&\operatorname{Pred}(00)=\{2\},\\
&\operatorname{Pred}(11)
 =\operatorname{Pred}(12)
 =\operatorname{Pred}(21)=\{0\},\\
&\operatorname{Pred}(22)=\{0,1\},
\end{aligned}
\]
whereas
\[
\operatorname{Pred}(01)
=\operatorname{Pred}(02)
=\operatorname{Pred}(10)
=\operatorname{Pred}(20)
=\emptyset.
\]
We call \(01,02,10,20\) the bad pairs.

Index the symbols in every level word starting from \(0\). Every pair
beginning at an even position is a sibling pair. Consequently, every
occurrence of a bad pair in a level word must begin at an odd position.

Consider the constant-length substitution
\[
\tau(0)=12,\qquad
\tau(1)=22,\qquad
\tau(2)=00.
\]
Each word \(\tau(a)\) is an admissible pair of children of \(a\). For
\(n\geq1\), define
\[
u_n:=\tau^{n-1}(02).
\]
The first few words are
\[
u_1=02,\qquad
u_2=1200,\qquad
u_3=22001212,
\]
and
\[
|u_n|=2^n.
\]

For each \(n\geq1\), let \(\mathcal U_n\) be the collection of words
obtained from \(u_n\) by replacing an arbitrary subset of its occurrences
of \(1\) by \(0\). We claim that if \(z\in\mathcal U_n\) occurs in a level
word at position \(j\), then
\begin{equation}
\label{eq:dyadic-alignment}
z=u_n
\qquad\text{and}\qquad
j\equiv2^{n-1}\pmod{2^n}.
\end{equation}

We prove the claim by induction on \(n\). For \(n=1\), we have
\(z=u_1=02\). Since \(02\) is a bad pair, its initial position \(j\)
must be odd. Hence
\[
j\equiv1\pmod2.
\]

For \(n=2\), the only possibilities are
\[
z=1200
\qquad\text{or}\qquad
z=0200.
\]
The second word contains the bad pairs \(02\) and \(20\) beginning at
consecutive positions. This is impossible, since both occurrences would
have to begin at odd positions. Therefore
\[
z=1200.
\]

The pair \(20\) in \(1200\) begins at relative position \(1\). Thus
\(j+1\) is odd, and hence \(j\) is even. The two substitution blocks
\[
12\mid 00
\]
are therefore aligned with sibling blocks. Their predecessors are uniquely
\(0\) and \(2\), respectively. Consequently, one level above there is an
occurrence of \(02\) at position \(j/2\). Since \(02\) is a bad pair,
\(j/2\) must be odd. It follows that
\[
j\equiv2\pmod4.
\]

Now suppose that \(n\geq3\) and that the claim holds for \(n-1\).
The word \(u_1=02\) contains both \(0\) and \(2\). Moreover,
\(\tau(0)=12\) contains \(2\), while \(\tau(2)=00\) contains \(0\).
It follows inductively that every \(u_k\) contains both \(0\) and \(2\).
In particular, \(u_{n-2}\) contains \(0\), so
\[
u_{n-1}=\tau(u_{n-2})
\]
contains the block \(\tau(0)=12\). Therefore
\(u_n=\tau(u_{n-1})\) contains
\[
\tau(12)=2200.
\]
Since \(\tau\) has constant length \(2\), this occurrence of \(2200\)
begins at an even relative position.

The block \(2200\) contains no occurrence of \(1\), so it remains
unchanged in every \(z\in\mathcal U_n\). Its internal bad pair \(20\)
begins at an odd relative position. Since every bad pair in a level word
must begin at an odd position, the initial position \(j\) of \(z\) must
be even.

It follows that all length-two substitution blocks in \(z\) are aligned
with sibling blocks. Every occurrence of \(1\) in \(u_n\) is the first
symbol of an aligned block \(12\). Replacing such a \(1\) by \(0\)
would produce the forbidden sibling block \(02\). Therefore no such
replacement is possible, and hence
\[
z=u_n.
\]

Desubstituting the aligned blocks gives
\[
12\longmapsto0,\qquad
00\longmapsto2,\qquad
22\longmapsto0\ \text{or}\ 1.
\]
Thus the corresponding parent word is obtained from \(u_{n-1}\) by
possibly replacing some occurrences of \(1\) by \(0\). In other words,
the parent word belongs to \(\mathcal U_{n-1}\), and it occurs at
position \(j/2\). By the induction hypothesis, this parent word is
exactly \(u_{n-1}\), and
\[
\frac{j}{2}\equiv2^{n-2}\pmod{2^{n-1}}.
\]
Multiplying this congruence by \(2\), we obtain
\[
j\equiv2^{n-1}\pmod{2^n}.
\]
This proves \eqref{eq:dyadic-alignment}.

We next verify that \(u_n\in L(\pi(T_M))\) and that its connecting-length
set contains arbitrarily large elements. The word \(0022\) occurs as a
second-level word of a tree rooted at \(0\): choose \(2\) and \(1\) as
the two children of the root, and then choose \(00\) and \(22\) as their
respective pairs of children. Define
\[
v_n:=\tau^{n-1}(0022).
\]
Then \(v_n\) is a level word and
\[
|v_n|=2^{n+1}.
\]
Since \(02\) is the middle subword of \(0022\), the word \(u_n\) occurs as a subword of \(v_n\). By Lemma~\ref{lem:periodic},
\[
v_n^\infty\in\pi(T_M).
\]
In particular,
\[
u_n\in L(\pi(T_M)).
\]

Recall that, for \(u, v\in L(\pi(T_M))\),
\[
N(u, v)
 :=
 \left\{
 m\in\mathbb N_0:
 \text{there exists }w\in A^m
 \text{ such that }uwv\in L(\pi(T_M))
 \right\}.
\]
In the periodic point \(v_n^\infty\), occurrences of \(u_n\) whose
initial positions differ by \(k|v_n|\) give a connecting word of length
\[
k|v_n|-|u_n|
 =k2^{n+1}-2^n
 =(2k-1)2^n.
\]
Consequently,
\begin{equation}
\label{eq:return-existence}
(2k-1)2^n\in N(u_n,u_n)
\qquad
\text{for every }k\geq1.
\end{equation}

On the other hand, suppose that
\[
u_nwu_n\in L(\pi(T_M)),
\qquad |w|=m.
\]
By the definition of the projected system, this word occurs as a subword
of some level word. The initial positions of the two occurrences of
\(u_n\) differ by
\[
|u_n|+m=2^n+m.
\]
By \eqref{eq:dyadic-alignment}, both positions are congruent to
\(2^{n-1}\) modulo \(2^n\). Hence
\[
2^n\mid m.
\]
Therefore
\begin{equation}
\label{eq:return-divisibility}
N(u_n,u_n)\subseteq2^n\mathbb N_0.
\end{equation}

Suppose, toward a contradiction, that \(\pi(T_M)\) is sofic. Since
\(\pi(T_M)\) is transitive, it admits a finite irreducible labeled-graph
presentation \(G\). Let
\[
p:=
\gcd\{
|\gamma|:
\gamma\text{ is a nontrivial closed directed walk in }G
\}
\]
be the period of the underlying irreducible graph.

Write \(G=(V,E,\ell)\), where \(\ell:E\to A\) is the edge-labeling map.
For \(q,r\in V\), define
\[
L_G(q,r)
 :=
 \{m\in\mathbb N_0:
 \text{there exists a path of length \(m\) from \(q\) to \(r\)}\}.
\]

Let
\[
V=V_0\sqcup V_1\sqcup\cdots\sqcup V_{p-1}
\]
be the cyclic decomposition of the underlying directed graph of \(G\).
Every edge goes from \(V_i\) to \(V_{i+1\pmod p}\). Moreover, if
\(q\in V_i\) and \(r\in V_j\), then there exists \(N(q,r)\) such that
\[
L_G(q,r)\cap[N(q,r),\infty)
 =
 \{m\geq N(q,r):m\equiv j-i\pmod p\}.
\]
In particular, for every \(m\geq N(q,r)\),
\[
m\in L_G(q,r)
\quad\Longleftrightarrow\quad
m+p\in L_G(q,r).
\]

Since \(V\) is finite, we may choose
\[
N_0:=\max\{N(q,r):q,r\in V\}.
\]
This choice is independent of the words considered below.

For \(u, v\in L(\pi(T_M))\), define
\[
\operatorname{End}(u)
 :=
 \{q\in V:
 \text{there exists an \(u\)-labeled path ending at \(q\)}\}
\]
and
\[
\operatorname{Beg}(v)
 :=
 \{r\in V:
 \text{there exists a \(v\)-labeled path beginning at \(r\)}\}.
\]
Since only the length of the connecting word is prescribed, rather than
the word itself, we have
\[
N(u, v)
 =
 \bigcup_{\substack{
 q\in\operatorname{End}(u)\\
 r\in\operatorname{Beg}(v)}}
 L_G(q,r).
\]
Indeed, if a path of length \(m\) from \(q\) to \(r\) has label \(w\),
then \(|w|=m\). Concatenating an \(u\)-labeled path ending at \(q\),
this \(w\)-labeled path, and a \(v\)-labeled path beginning at \(r\)
produces an \(uwv\)-labeled path. Conversely, every \(uwv\)-labeled
path can be split in this way.

It follows that, for every \(u, v\in L(\pi(T_M))\) and every \(m\geq N_0\),
\begin{equation}
\label{eq:sofic-eventual-periodicity}
m\in N(u, v)
\quad\Longleftrightarrow\quad
m+p\in N(u, v).
\end{equation}

Choose \(n\) sufficiently large that
\[
2^n>p.
\]
By \eqref{eq:return-existence}, we may choose \(k\) sufficiently large
that
\[
m:=(2k-1)2^n\geq N_0
\qquad\text{and}\qquad
m\in N(u_n,u_n).
\]
Equation \eqref{eq:sofic-eventual-periodicity} then implies that
\[
m+p\in N(u_n,u_n).
\]
By \eqref{eq:return-divisibility}, both \(m\) and \(m+p\) are divisible
by \(2^n\). Therefore
\[
2^n\mid p,
\]
contradicting \(0<p<2^n\). Hence \(\pi(T_M)\) is not sofic.
\end{proof}

\begin{proof}[Proof of Theorem \ref{thm:effective}]
Fix a finite word $u$ of length $m$, and let
\[
N=\min\{n\ge0:d^n\ge m\}.
\]
By Lemma~\ref{lem:periodic} together with the definition of the
projected system, it suffices to decide whether $u$ appears as a
subword of some level word of $T_M$.

Every level word above level $N$ is naturally decomposed into
consecutive level-$N$ words. Since each level-$N$ word has length
$d^N\ge m$, every occurrence of $u$ is determined by a decomposition
\[
u=u_1u_2,
\]
where $u_1$ is a (possibly empty) suffix of one level-$N$ word and
$u_2$ is a (possibly empty) prefix of the next one.

For each decomposition, compute all admissible level-$N$ words ending
with $u_1$ and all admissible level-$N$ words beginning with $u_2$.
Since $T_{\Sigma^N}$ is finite, this requires only finitely many
computations. For each such word, record its root label. Since the
admissibility of a hom Markov tree shift depends only on the labels of
adjacent vertices, these root labels completely determine whether the
corresponding level-$N$ words can occur as adjacent blocks in a higher
level word.

It therefore remains to determine whether two given root labels can
occur in adjacent level-$N$ blocks.

If two root labels admit a common predecessor, then one constructs the
upper part of the tree from this common predecessor and attaches the
corresponding level-$N$ trees below the two descendant vertices. The
resulting tree belongs to $T_M$, and the two level-$N$ words occur as
adjacent blocks.

Conversely, suppose two adjacent level-$N$ blocks with root labels
$b$ and $c$ occur in a tree of $T_M$. Then there exist a symbol
$a\in A$ and an integer $k\ge0$ such that
\[
(M^k)_{a,b}>0
\qquad\text{and}\qquad
(M^k)_{a,c}>0.
\]
Consider the directed graph on $A\times A$, where
\[
(x,y)\longrightarrow(x',y')
\]
whenever
\[
M_{x,x'}=1
\qquad\text{and}\qquad
M_{y,y'}=1.
\]
The existence of such $a$ and $k$ means that $(b,c)$ is reachable from
a diagonal vertex $(a,a)$. Choose a shortest such path. Since no
vertex on a shortest path can repeat, and the product graph has only
$|A|^2$ vertices, its length is at most $|A|^2-1$. Hence there exist
$a'\in A$ and an integer
\[
0\le\ell\le |A|^2-1
\]
such that
\[
(M^\ell)_{a',b}>0
\qquad\text{and}\qquad
(M^\ell)_{a',c}>0.
\]

Therefore it suffices to examine every decomposition of $u$, every
resulting pair of root labels, every symbol $a\in A$, and every
integer $0\le\ell\le |A|^2-1$. Since each of these sets is finite, this
procedure terminates after finitely many steps and accepts precisely
when $u\in L(\pi(T_M))$.

Hence there exists an algorithm deciding whether an arbitrary finite
word belongs to $L(\pi(T_M))$. Therefore the language of
$\pi(T_M)$ is decidable. Its complement, namely the set of forbidden
words defining $\pi(T_M)$, is therefore recursively enumerable.
Consequently, $\pi(T_M)$ is an effective subshift.
\end{proof}

\subsection{Proofs of Section \ref{sec5}}\label{pf 2.4}
This subsection develops the entropy theory of projected systems. We prove the existence of the surface and hidden entropies, establish the entropy decomposition, and characterize the positivity of entropy.
\begin{proof}[Proof of Theorem \ref{thm:surface-entropy}]
For $n\ge0$, let $u\in T_{\Sigma^{n+1}}$. Then there exists
$t\in T$ such that $t|_{\Sigma^{n+1}}=u$. Since $T$ is invariant under $\sigma_i$ for every $i\in\Sigma$, we have $\sigma_i(t)\in T$, and hence $\sigma_i(t)|_{\Sigma^n}\in T_{\Sigma^n}$ for every $i\in\Sigma$. Moreover, $u$ is obtained by concatenating the words $\sigma_i(t)|_{\Sigma^n}$, where $i$ ranges over $\Sigma$. Therefore
\[
T_{\Sigma^{n+1}}
\subseteq
(T_{\Sigma^n})^{|\Sigma|}.
\]

It follows that
\[
|T_{\Sigma^{n+1}}|
\le
|T_{\Sigma^n}|^{|\Sigma|},
\]
so the sequence
$a_n=\log|T_{\Sigma^n}|/|\Sigma|^n$ is decreasing. Hence
\[
s:=\lim_{n\to\infty}a_n=\inf_{n\geq 0}a_n
\]
exists. Since
\[
\lim_{n\to\infty}
\frac{|\Sigma^n|}{|\Delta_n|}
=
\frac{|\Sigma|-1}{|\Sigma|},
\]
the limit in \eqref{h_S} exists and
\begin{equation}\label{eq1}
h_S(T)
=
\frac{|\Sigma|-1}{|\Sigma|}\,s.
\end{equation}

Now assume that every word in $T_{\Sigma^n}$ appears as a subword of some point in $\pi(T)$ for every $n\ge0$. We show that $s=h(\pi(T))$. By assumption,
\[
|T_{\Sigma^n}|
\le
|L_{|\Sigma|^n}(\pi(T))|.
\]
Hence
\[
a_n
\le
\frac{\log|L_{|\Sigma|^n}(\pi(T))|}{|\Sigma|^n}.
\]
Passing to the limit yields $s\le h(\pi(T))$.

Conversely, fix $r\ge0$, and let $u\in L_k(\pi(T))$ with
$k\ge|\Sigma|^r$. By the definition of $\pi(T)$, the word $u$ appears as a subword of some word in $T_{\Sigma^m}$ for some $m\ge r$. We first observe that
\[
T_{\Sigma^m}
\subseteq
(T_{\Sigma^r})^{|\Sigma|^{m-r}}.
\]
Indeed, let $v\in T_{\Sigma^m}$ and choose $t\in T$ such that
$t|_{\Sigma^m}=v$. For each $w\in\Sigma^{m-r}$, the shift invariance of $T$ implies that $\sigma_w(t)\in T$, and hence
$\sigma_w(t)|_{\Sigma^r}\in T_{\Sigma^r}$. Since $v$ is obtained by concatenating the level-$r$ words $\sigma_w(t)|_{\Sigma^r}$, where $w$ ranges over $\Sigma^{m-r}$ in lexicographic order, we conclude that
$v\in(T_{\Sigma^r})^{|\Sigma|^{m-r}}$.

Therefore every word in $T_{\Sigma^m}$ is a concatenation of words in $T_{\Sigma^r}$, each of length $|\Sigma|^r$. Consequently, $u$ intersects at most
\[
\left\lceil\frac{k}{|\Sigma|^r}\right\rceil+2
\]
such blocks, and its initial position within the first block has at most $|\Sigma|^r$ possibilities. Hence
\[
|L_k(\pi(T))|
\le
|\Sigma|^r
|T_{\Sigma^r}|^{\left\lceil k/|\Sigma|^r\right\rceil+2}.
\]

Taking logarithms, dividing by $k$, and letting $k\to\infty$, we obtain $h(\pi(T))\le \log|T_{\Sigma^r}|/|\Sigma|^r=a_r$. Letting $r\to\infty$
gives $h(\pi(T))\le s$. Together with the opposite inequality proved above, we conclude that $h(\pi(T))=s$. The desired identity now follows from \eqref{eq1}.
\end{proof}

\begin{proof}[Proof of Theorem \ref{thm h_H}]
For $n\geq 0$, let $a_n=
\max_{u\in T_{\Sigma^n}}
|T_{\Delta_n}(u)|$. We first prove that
\begin{equation}\label{Heq1}
a_{n+1}\le |A|a_n^{|\Sigma|}.
\end{equation}

Let $u\in T_{\Sigma^{n+1}}$. For each $i\in\Sigma$, let $u_i$ be the level-$n$ word defined by $u_i(w)=u(iw)$ for $w\in\Sigma^n$. Then $u_i\in T_{\Sigma^n}$. Let $v\in T_{\Delta_{n+1}}(u)$. The pattern $v$ is determined by its root label and its restrictions to the principal subtrees rooted at the vertices $i\in\Sigma$. The root label has at most $|A|$ choices. For each $i\in\Sigma$, define
$v_i(w)=v(iw)$ for $w\in\Delta_n$. Then
$v_i\in T_{\Delta_n}$ and $v_i|_{\Sigma^n}=u_i$, so
$v_i\in T_{\Delta_n}(u_i)$. Hence
\[
|T_{\Delta_{n+1}}(u)|
\le
|A|
\prod_{i\in\Sigma}
|T_{\Delta_n}(u_i)|
\le
|A|a_n^{|\Sigma|}.
\]
Taking the maximum over $u\in T_{\Sigma^{n+1}}$ gives \eqref{Heq1}.

Now set $b_n=\log a_n/|\Sigma|^n$. The inequality above gives
\[
b_{n+1}
\le
b_n+
\frac{\log |A|}{|\Sigma|^{n+1}}.
\]
Let
\[
c_n=
b_n+
\frac{\log |A|}{(|\Sigma|-1)|\Sigma|^n}.
\]
Then $(c_n)_{n\geq 0}$ is decreasing. Indeed,
\[
c_{n+1}
\le
b_n+
\frac{\log |A|}{|\Sigma|^{n+1}}
+
\frac{\log |A|}{(|\Sigma|-1)|\Sigma|^{n+1}}
=
c_n.
\]
Since $b_n\ge0$, the sequence $(c_n)_{n\geq 0}$ is bounded from below, and hence converges to $\inf_{n\geq 0} c_n$. Moreover, $c_n-b_n\to0$, so $\lim_{n\to\infty}b_n$ exists.

Finally, since
\[
\lim_{n\to\infty}
\frac{|\Sigma|^n}{|\Delta_n|}
=
\frac{|\Sigma|-1}{|\Sigma|},
\]
the limit in \eqref{h_H} exists and equals to \eqref{Heq0}.
\end{proof}

\begin{proof}[Proof of Theorem \ref{thm:entropy-decomposition}]
For each $n\ge0$, every pattern in $T_{\Delta_n}$ has a unique
restriction to $\Sigma^n$. Therefore
\(
T_{\Delta_n}
=
\sqcup_{u\in T_{\Sigma^n}}
T_{\Delta_n}(u),
\)
and taking cardinalities gives
\begin{equation}\label{eq:fiber-count}
|T_{\Delta_n}|
=
\sum_{u\in T_{\Sigma^n}}
|T_{\Delta_n}(u)|.
\end{equation}

Since every word in $T_{\Sigma^n}$ is the restriction of some pattern in
$T_{\Delta_n}$, the set $T_{\Delta_n}(u)$ is nonempty for every
$u\in T_{\Sigma^n}$. Hence each term in the summation
\eqref{eq:fiber-count} is at least one, and the summation is also at
least its largest term. Therefore
\begin{equation}\label{main eq}
|T_{\Delta_n}|
\ge
|T_{\Sigma^n}|,
\qquad
|T_{\Delta_n}|
\ge
\max_{u\in T_{\Sigma^n}}
|T_{\Delta_n}(u)|.
\end{equation}
Taking logarithms, dividing by $|\Delta_n|$, and passing to the limit
yields
\[
h_T(T)
\ge
\max\{h_S(T),h_H(T)\}.
\]

On the other hand, each term in the summation
\eqref{eq:fiber-count} is bounded above by
\(
\max_{u\in T_{\Sigma^n}}
|T_{\Delta_n}(u)|.
\)
Since there are exactly $|T_{\Sigma^n}|$ terms in the summation,
\eqref{eq:fiber-count} implies that
\begin{equation}\label{main eq 2}
    |T_{\Delta_n}|
\le
|T_{\Sigma^n}|
\max_{u\in T_{\Sigma^n}}
|T_{\Delta_n}(u)|.
\end{equation}
Taking logarithms, dividing by $|\Delta_n|$, and passing to the limit
gives
\[
h_T(T)
\le
h_S(T)+h_H(T).
\]
\end{proof}

\begin{proof}[Proof of Corollary \ref{cor:upper-equality}]
\item[(1).] By \eqref{main eq 2}, we have
\[
\frac{|T_{\Sigma^n}|
\max_{u\in T_{\Sigma^n}}
|T_{\Delta_n}(u)|}
{|T_{\Delta_n}|}
\ge1.
\]
Taking logarithms, dividing by $|\Delta_n|$, and passing to the limit,
we obtain
\begin{equation}\label{cor5.4 1}
h_S(T)+h_H(T)-h_T(T)
=
\lim_{n\to\infty}
\frac{1}{|\Delta_n|}
\log
\frac{|T_{\Sigma^n}|
\max_{u\in T_{\Sigma^n}}
|T_{\Delta_n}(u)|}
{|T_{\Delta_n}|}.
\end{equation}
Since the quotient is at least one, the limit on the right-hand side of
\eqref{cor5.4 1} is nonnegative. Therefore the upper bound is attained
if and only if this limit is zero, which is equivalent to
\eqref{cor5.4 0}.

\item[(2).] By \eqref{main eq}, we have
\[
\frac{|T_{\Delta_n}|}
{
\max\!\left\{
|T_{\Sigma^n}|,
\,
\max_{u\in T_{\Sigma^n}}
|T_{\Delta_n}(u)|
\right\}}
\ge1.
\]
Taking logarithms, dividing by $|\Delta_n|$, and passing to the limit,
we obtain
\begin{equation}\label{cor5.5 1}
h_T-\max\{h_S,h_H\}
=
\lim_{n\to\infty}
\frac{1}{|\Delta_n|}
\log
\frac{|T_{\Delta_n}|}
{
\max\!\left\{
|T_{\Sigma^n}|,
\,
\max_{u\in T_{\Sigma^n}}
|T_{\Delta_n}(u)|
\right\}}.
\end{equation}
Since the quotient is at least one, the limit on the right-hand side of
\eqref{cor5.5 1} is nonnegative. Therefore the lower bound is attained
if and only if this limit is zero, which is equivalent to
\eqref{cor5.5 0}.
\end{proof}

\begin{proof}[Proof of Corollary \ref{cor:positive}]
The upper bound in Theorem~\ref{thm:entropy-decomposition}
implies that if $h_T(T)>0$, then at least one of
$h_S(T)$ and $h_H(T)$ is positive. Conversely, if either $h_S(T)$ or $h_H(T)$ is positive, then the lower bound in Theorem~\ref{thm:entropy-decomposition} gives
\[h_T(T)\ge\max\{h_S(T),h_H(T)\}>0.\]
\end{proof}
We are now in a position to prove the second main result.

\begin{proof}[Proof of Theorem \ref{thm:positive-characterization}] 
\item[$(1)\Rightarrow(5)\Rightarrow(3)\Rightarrow(1)$.] Assume that $h_T(T_M)>0$. We first show that there exists a symbol $i\in A$ satisfying
\[
\sum_{j\in A}M_{ij}\ge2.
\]
Indeed, suppose on the contrary that every row sum of $M$ is at most one. Since $M$ has no zero rows, every row sum is exactly one. Consequently, once the label at the root is fixed, the labels on $\Delta_n$ are uniquely determined. Hence $|T_{\Delta_n}|\le |A|$ for every $n\ge0$, which implies $h_T(T_M)=0$, contradicting the assumption. Therefore there exists $i\in A$ having at least two admissible successors. Second, we show that $(5)$ implies $(3)$. Fix such a symbol $i$, and label every vertex on level $n-1$ by $i$. Since $i$ has at least two admissible successors, every vertex on level $n-1$ admits at least two independent choices for the labels of its children. Therefore
\[
|T_{\Sigma^n}|
\ge
2^{|\Sigma^{\,n-1}|},
\]
which implies $h_S(T_M)>0$. Finally, we show $(3)$ implies $(1)$. The implication
$h_S(T_M)>0\Rightarrow h_T(T_M)>0$ follows immediately from
Corollary~\ref{cor:positive}. Hence $(1)$, $(3)$ and $(5)$ are equivalent.

\item[$(3)\iff (4)$.] Since $M$ has no zero rows and no zero columns, every admissible level word belongs to the language of the projected system $\pi(T_M)$. Therefore Theorem~\ref{thm:surface-entropy} implies that {\rm(3)} and {\rm(4)} are equivalent.

\item[$(1)\iff (2)$.] Assume that $h_T(T_M)>0$. By the first part of the proof, there exists a symbol $i$ having at least two admissible successors. By simultaneously permuting the rows and columns of $M$, we may assume that $M$ is in block upper triangular form
\[
M=
\begin{pmatrix}
M_1 & * & \cdots & *\\
0   & M_2 & \cdots & *\\
\vdots & \vdots & \ddots & \vdots\\
0 & 0 & \cdots & M_k
\end{pmatrix},
\]
where each diagonal block is irreducible. Let $i$ belong to the irreducible block $M_m$. We distinguish two cases.

{\bf Case 1.} Suppose that two admissible successors $j_1$ and $j_2$ of $i$ both belong to the irreducible block $M_m$. Since $M_m$ is irreducible, there exist admissible paths from $j_1$ to $i$ and from $j_2$ to $i$. Consequently, there exist two distinct admissible loops based at $i$. If necessary, repeat these loops so that they have the same length, namely the least common multiple of their original lengths. Denote the resulting loops by
\[
p_1:i=a_0,a_1,\ldots,a_N=i,
\]
and
\[
p_2:i=b_0,b_1,\ldots,b_N=i.
\]
Since $j_1\neq j_2$, the two loops are distinct.

{\bf Case 2.}
Suppose that one admissible successor of $i$, say $j_1$, does not belong to the irreducible block $M_m$. Since $M$ is in block upper triangular form, $j_1$ belongs to some block $M_t$ with $t>m$. Let
\[
p_1:i=c_0,c_1,\ldots,c_{n_1}=i
\]
be an admissible loop contained entirely in $M_m$, where $n_1$ denotes its length.

Fix an integer
\[
N\ge n_1(|A|+1)+1.
\]
For each integer
\[
q=0,1,\ldots,|A|,
\]
consider the following admissible path. First traverse the loop $p_1$ exactly $q$ times, then take the edge
\[
i\longrightarrow j_1,
\]
and finally continue along any admissible path until the total length is equal to $N$. Such a continuation always exists since $M$ has no zero rows.

Thus we obtain $|A|+1$ admissible paths of length $N$, namely
\[
\gamma_q,\qquad q=0,1,\ldots,|A|.
\]
These paths are pairwise distinct. Indeed, before reaching $j_1$, the path $\gamma_q$ remains entirely inside the irreducible block $M_m$, whereas after taking the edge $i\to j_1$, it can never return to $M_m$, because every edge between different blocks goes from a lower block to a higher block. Consequently, the number of symbols belonging
to $M_m$ occurring in $\gamma_q$ is precisely
\[
qn_1+1,
\]
which is different for different values of $q$. Hence the paths $\gamma_0,\gamma_1,\ldots,\gamma_{|A|}$ are all distinct.

On the other hand, each path terminates at a symbol of $A$, while there are only $|A|$ possible terminal symbols. By the pigeonhole principle, there exist two distinct paths among
\[
\gamma_0,\gamma_1,\ldots,\gamma_{|A|}
\]
having the same terminal symbol. Denote these two paths by
\[
p_1' :
i=a_0,a_1,\ldots,a_N=b,
\]
and
\[
p_2'
:
i=b_0,b_1,\ldots,b_N=b.
\]
They have the same initial symbol $i$, the same terminal symbol $b$, and the same length $N$, but are distinct. This completes the construction required in both cases.

In either case, we have obtained two distinct admissible paths
\[
p_1
:
i=a_0,a_1,\ldots,a_N=b,
\]
and
\[
p_2
:
i=b_0,b_1,\ldots,b_N=b,
\]
having the same initial symbol $i$, the same terminal symbol $b$, and the same length $N$.

Fix an integer $k\ge0$. Since $M$ has no zero columns, the constant word $i^{\Sigma^k}$ on level $k$ extends to an admissible pattern on $\Delta_k$. We now use these two paths to construct exponentially many admissible extensions of a fixed boundary word. Starting from each vertex of level $k$, independently choose either the path $p_1$ or the path $p_2$, and place the corresponding labels along the next $N$ levels. Since both paths terminate at the same symbol $b$, every resulting pattern has the same restriction
\[
b^{\Sigma^{k+N}}
\]
on level $k+N$. On the other hand, different choices of $p_1$ and $p_2$ at the vertices of level $k$ produce different admissible patterns on $\Delta_{k+N}$. Therefore
\[
\left|
T_{\Delta_{k+N}}
\!\left(
b^{\Sigma^{k+N}}
\right)
\right|
\ge
2^{|\Sigma^k|}.
\]
It follows that
\[
\max_{u\in T_{\Sigma^{k+N}}}
|T_{\Delta_{k+N}}(u)|
\ge
2^{|\Sigma^k|}.
\]
Hence
\[
\begin{aligned}
h_H(T_M)
&=
\lim_{n\to\infty}
\frac1{|\Delta_n|}
\log
\max_{u\in T_{\Sigma^n}}
|T_{\Delta_n}(u)|     \\
&\ge
\lim_{k\to\infty}
\frac{|\Sigma^k|\log2}
{|\Delta_{k+N}|}      \\
&=
\frac{(|\Sigma|-1)\log2}
{|\Sigma|^{N+1}}
>0.
\end{aligned}
\]
Therefore {\rm(1)} implies {\rm(2)}. Since the converse implication follows from Corollary~\ref{cor:positive}, conditions {\rm(1)} and {\rm(2)} are equivalent. 
\end{proof}

\subsection{Proofs of Section \ref{sec6}}\label{pf 3}
This subsection completes the paper by proving the results on ray projections, including their soficity and the characterization of their mixing and entropy through Fischer covers.
\begin{proof}[Proof of Theorem \ref{thm ray1}]
Since $T$ is a TSFT, we may choose $n\ge 0$ sufficiently large so that $K_j\subseteq \Delta_n:=\cup_{k=0}^{n}\Sigma^k$ for all
$1\le j\le m$. Let $Q=T_{\Delta_n}$. Then a tree
$t\in A^{\Sigma^*}$ belongs to $T$ if and only if every
$\Delta_n$-block occurring in $t$ belongs to $Q$.

Fix $i\in\Sigma$. We construct a finite labelled graph
$\mathcal G_i=(Q,E_i,\lambda)$ as follows. For $u,v\in Q$, draw an edge $e=(u,v)\in E_i$ whenever there exists a block $w\in T_{\Delta_{n+1}}$ such that $w|_{\Delta_n}=u$ and $(\sigma_i w)|_{\Delta_n}=v$. Assign to this edge the label $\lambda(e)=u(\epsilon)$.

Let $X_{\mathcal G_i}$ be the shift space presented by the labelled graph $\mathcal G_i$, that is,
$X_{\mathcal G_i}=\{(\lambda(e_k))_{k\ge0}: e_0e_1e_2\cdots
\text{ is an infinite path in } \mathcal G_i\}$. We now show that $\pi_i(T)=X_{\mathcal G_i}$.

Let $t\in T$. For each $k\ge0$, define
$u_k=t|_{i^k\Delta_n}$. Then $u_k\in Q$. Moreover,
$t|_{i^k\Delta_{n+1}}\in T_{\Delta_{n+1}}$ determines an edge
$e_k=(u_k, u_{k+1})\in E_i$. Since $\lambda(e_k)=u_k(\epsilon)=t(i^k)$, the label sequence of the infinite path $e_0e_1e_2\cdots$ is exactly $(t(i^k))_{k\ge0}=t|_{P}$ with $P=\{\epsilon, i, i^2, ...\}$.
Therefore, $\{\,t|_P:t\in T\,\}\subseteq X_{\mathcal G_i}$.
Since $X_{\mathcal G_i}$ is a closed subset of $A^{\mathbb N}$, we obtain
$\pi_P(T)=\overline{\{\,t|_P:t\in T\,\}}\subseteq X_{\mathcal G_i}$.

Conversely, let $e_0e_1e_2\cdots$ be an infinite path in
$\mathcal G_i$, where $e_k=(u_k,u_{k+1})$. Since $u_k\in Q=T_{\Delta_n}$, for each $k\ge0$ choose a tree
$t^{(k)}\in T$ such that $t^{(k)}|_{\Delta_n}=u_k$. Fix $N\ge0$. We define a tree $t_N\in A^{\Sigma^*}$ by gluing the trees $t^{(0)},t^{(1)},\ldots,t^{(N)}$ along the ray
$\epsilon,i,i^2,\ldots$. More precisely, for $0\le k<N$, set
$t_N(i^k v)=t^{(k)}(v)$ for every $v\in \Sigma^*\setminus i\Sigma^*$, and set $t_N(i^N v)=t^{(N)}(v)$ for every $v\in\Sigma^*$. By construction, $t_N|_{i^k\Delta_n}=u_k$ for every $0\le k\le N$.

We claim that $t_N\in T$. Since $T$ is determined by the admissible $\Delta_n$-blocks $Q$, it suffices to prove that every $\Delta_n$-block occurring in $t_N$ belongs to $Q$. Let $B$ be a $\Delta_n$-block occurring in $t_N$, rooted at some vertex $v\in\Sigma^*$. If $v$ is not one of the vertices
$\epsilon,i,i^2,\ldots,i^N$, then $B$ is entirely contained in one of the copied regions $i^k\Sigma^*\setminus i^{k+1}\Sigma^*$, or in the final subtree $i^N\Sigma^*$. Hence $B$ coincides with a $\Delta_n$-block occurring in some tree $t^{(k)}\in T$, and therefore $B\in Q$. If $v=i^k$ for some $0\le k\le N$, then the $\Delta_n$-block of $t_N$ rooted at $v$ is exactly $u_k$. Since $u_k\in Q$, this block is also admissible. Thus every $\Delta_n$-block occurring in $t_N$ belongs to $Q$. Hence $t_N\in T$.

For each $k\ge0$, let $C_k=\{t\in T:t|_{i^k\Delta_n}=u_k\}$. Each $C_k$ is closed in the compact space $T$. Since
$t_N\in\cap_{k=0}^{N}C_k$, we have
$\cap_{k=0}^{N}C_k\neq\varnothing$ for every $N\ge0$. Therefore $\{C_k\}_{k\ge0}$ has the finite intersection property. By compactness of $T$, $\cap_{k\ge0}C_k\neq\varnothing$. Choose $t\in\cap_{k\ge0}C_k$. Then $t|_{i^k\Delta_n}=u_k$ for every
$k\ge0$. Consequently, $t(i^k)=u_k(\epsilon)=\lambda(e_k)$ for all $k\ge0$. Hence $t|_P=(\lambda(e_k))_{k\ge0}$, and therefore
$X_{\mathcal G_i}\subseteq \pi_i(T)$.

Therefore $\pi_i(T)=X_{\mathcal G_i}$. Since $\mathcal G_i$ is a finite labelled graph, $\pi_i(T)$ is a one-sided sofic shift.
\end{proof}

\begin{proof}[Proof of Theorem \ref{thm ray2}]
For an irreducible sofic shift, topologically mixing is equivalent to the
aperiodicity of its Fischer cover. By the Perron--Frobenius theorem,
this is equivalent to the primitivity of the adjacency matrix $M_i$.
\end{proof}

\begin{proof}[Proof of Theorem \ref{thm ray3}]
Since $\mathcal F_i$ is a finite irreducible presentation of
$\pi_i(T)$, the classical entropy formula for irreducible sofic shifts implies that the entropy of $\pi_i(T)$ is $\log\rho(M_i)$.
\end{proof}

\section{Acknowledgment}
Ban is partially supported by the National Science and Technology Council, ROC (Contract No. NSTC 114-2115-M-004-003-MY2). Lai is partially supported by the National Science and Technology Council, ROC (Contract No. NSTC 114-2115-M-182-003-MY3). All authors thank the National Center for Theoretical Sciences for partial support.

{\bf Competing interests:} The author(s) declare none.

{\bf Data Availability:} No new data were created or analysed in this study.

\bibliographystyle{amsplain}
\bibliography{ban}
\end{document}